\documentclass[11pt,reqno]{amsart}
\usepackage{jaswal}

\newcommand{\Q}{\mathbb{Q}}
\newcommand{\Z}{\mathbb{Z}}
\newcommand{\Zp}{\mathbb{Z}_p}
\newcommand{\Qp}{\mathbb{Q}_p}
\DeclareMathOperator{\ord}{ord}
\DeclareMathOperator{\lcm}{lcm}
\newcommand{\cP}{\mathcal{P}}
\newcommand{\cE}{\mathcal{E}}
\newcommand{\cO}{\mathcal{O}}
\newcommand{\fp}{\mathfrak{p}}

\begin{document}

\title[The largest prime factor of $a^n-b^n$]{The largest prime factor of $\texorpdfstring{\boldsymbol{a^n-b^n}}{aⁿ−bⁿ}$ exceeds $\texorpdfstring{\boldsymbol{n^{3/2-\varepsilon}}}{n^(3/2−ε)}$\texorpdfstring{\\}{ } for almost all $\texorpdfstring{\boldsymbol{n}}{n}$}
\author{Manvir Jaswal}
\address{Toronto, Canada}
\email{manvirjaswal@icloud.com}
\urladdr{\url{https://manvirjaswal.github.io}}
\date{December 9, 2026}
\subjclass[2020]{Primary 11A41; Secondary 11A07, 11B39, 11J81}
\keywords{Largest prime factor, primitive prime divisors, Fermat quotients, Wieferich primes, interpolation determinants, Lucas and Lehmer numbers}
\hypersetup{pdftitle={The largest prime factor of a\textasciicircum n-b\textasciicircum n exceeds n\textasciicircum (3/2-ε) for almost all n},pdfauthor={Manvir Jaswal},pdfkeywords={Largest prime factor, primitive prime divisors, Fermat quotients, Wieferich primes, interpolation determinants, Lucas and Lehmer numbers}}

\begin{abstract}
For integers $a>b\ge1$ and $0<\varepsilon<1/2$, we prove that the largest prime factor of $a^n-b^n$ is at least $n^{3/2-\varepsilon}$ for all $n\le x$ outside a set of $O(x^{1-\varepsilon}\log\log x)$ integers, uniformly in $a$, $b$ and $\varepsilon$. The same holds for Lucas and Lehmer numbers, the Fibonacci numbers among them. Previous unconditional bounds were of the form $n^{1+o(1)}$; for $2^n-1$ and almost all $n$, Murata and Pomerance obtained $n^{4/3}/\log\log n$ under the generalized Riemann hypothesis. The new input is a bound for Fermat quotients: for a positive rational number $r\ne1$ of height $H$, the exponent of $p$ in $r^{p-1}-1$ is $O(\sqrt p\,\log H)$ on average over the primes $p$ of a dyadic interval, uniformly in $r$. The proof, following Matsusaka and Bachmann, uses an interpolation determinant that every prime of the interval with a large exponent divides to a high power.
\end{abstract}

\maketitle
\contents

\section{Introduction}\label{sec:intro}

For an integer $k\ge1$ let $P(k)$ be its largest prime factor, with $P(1)=1$, and let $a>b\ge1$ be integers. For $n>2$ one has $P(a^n-b^n)\ge n+1$, by theorems of Bang, Zsigmondy, and Birkhoff and Vandiver (see \cite[(1.2)]{Stewart13}), and Erd\H{o}s conjectured in 1965 that $P(2^n-1)/n\to\infty$ (see \cite[\S1]{Stewart13}). Stewart proved Erd\H{o}s's conjecture for every pair: for integers $a>b>0$,
\begin{equation}\label{eq:stewart}
P(a^n-b^n)>n\exp\Bigl(\frac{\log n}{104\log\log n}\Bigr)
\end{equation}
for all $n$ larger than a constant depending on the number of distinct prime factors of $ab$ \cite[(1.8)]{Stewart13}.

Our main result is the following.

\begin{theorem}\label{thm:main}
There is an effectively computable absolute constant $C$ such that for all integers $a>b\ge1$, all $0<\varepsilon<1/2$ and all $x\ge3$,
\begin{align*}
\#\{n\le x:\ P(a^n-b^n)<n^{3/2-\varepsilon}\}&\le C\,x^{1-\varepsilon}\log\log x,\\
\#\{q\le x\text{ prime}:\ P(a^q-b^q)<q^{3/2-\varepsilon}\}&\le C\,x^{1-\varepsilon}.
\end{align*}
\end{theorem}

Unconditionally, the lower bounds known before have the form $n^{1+o(1)}$ (\cref{tab:bounds}), and \cref{thm:main} raises the exponent from $1$ to $3/2-\varepsilon$ for almost all $n$. Under the generalized Riemann hypothesis, Murata and Pomerance had reached the exponent $4/3$ for $2^n-1$ and almost all $n$ \cite[Theorem~1]{MurataPomerance}.

The same holds, with another absolute constant $C'$ in place of $C$, for Lucas and Lehmer numbers (\cref{thm:lehmer}); for the Fibonacci numbers $F_n$ it reads
\begin{align*}
\#\{n\le x:\ P(F_n)<n^{3/2-\varepsilon}\}&\le C'x^{1-\varepsilon}\log\log x,\\
\#\{q\le x\text{ prime}:\ P(F_q)<q^{3/2-\varepsilon}\}&\le C'x^{1-\varepsilon}.
\end{align*}

\begin{table}[htbp]
\centering
\setlength{\tabcolsep}{4pt}
\begin{tabular}{@{}>{\raggedright\arraybackslash}p{127pt}l>{\raggedright\arraybackslash}p{80pt}>{\raggedright\arraybackslash}p{109pt}@{}}
\toprule
Lower bound & For & Assuming & By\\
\midrule
$n+1$ & $n>2$ & & Bang, Zsigmondy, Birkhoff and Vandiver; \mbox{see \cite[(1.2)]{Stewart13}}\\ \addlinespace
$n(\log n)^2/(f(n)\log\log n)$, any $f(n)\to\infty$ & almost all $n$ & & Stewart \mbox{\cite[Thm.~2, p.~431]{Stewart77}}\\ \addlinespace
$n\exp(\log n/(104\log\log n))$ & all large $n$ & & Stewart \mbox{\cite[(1.8)]{Stewart13}}\\ \addlinespace
$n^{4/3}/\log\log n$, for $2^n-1$ & almost all $n$ & GRH & Murata and Pomerance \mbox{\cite[Thm.~1]{MurataPomerance}}\\ \addlinespace
$\gg_{a,b,\varepsilon}n^{2-\varepsilon}$ & all $n$ & $abc$ & Murty and Wong \mbox{\cite[Thm.~2]{MurtyWong}}\\ \addlinespace
$\gg n^2/\tau(n)^2$ & all large $n$ & weak quasi-$abc$ & Banerjee \mbox{\cite[Thm.~1]{Banerjee}}\\ \addlinespace
$\gg_{a,D}n^2/(\log\log n)^2$, for $a^n-1$ & all large $n$ & $v_p(a^{p-1}-1)\le D$ & Murty and S\'eguin \mbox{\cite[Thm.~1.1, Rem.~1]{MurtySeguin}}\\
\midrule
$n^{3/2-\varepsilon}$ & almost all $n$ & & \cref{thm:main}\\
\bottomrule
\end{tabular}
\medskip
\caption{Lower bounds for the largest prime factor of $a^n-b^n$. Here $\tau(n)$ is the number of divisors of $n$.}\label{tab:bounds}
\end{table}

Before Stewart proved \eqref{eq:stewart}, unconditional bounds of larger order than $n$ had been proved for almost all $n$, and for large $n$ all of them follow from it. In 1975 Stewart proved that $P(a^n-b^n)/n\to\infty$ as $n$ runs through the integers with at most $\kappa\log\log n$ distinct prime factors, for any $\kappa$ with $0<\kappa<1/\log2$ \cite[Theorem~1]{Stewart75}; when $\kappa>1$ these integers include almost all $n$, since the number of distinct prime factors of $n$ has normal order $\log\log n$. Erd\H{o}s and Shorey \cite[(12)]{ErdosShorey} proved that $P(2^p-1)\ge p(\log p)^2/(\log\log p)^3$ for all primes $p$ outside a set of relative density zero, and Stewart's almost-all bound of 1977 is the one in \cref{tab:bounds}. Bilu, Gun and Hong \cite[Theorem~1.2]{BiluGunHong} proved a bound of the same shape as \eqref{eq:stewart}, with a smaller constant, whose range does not depend on the number of distinct prime factors of $ab$:
\[
P(a^n-b^n)\ge n\exp\Bigl(\frac{0.0005\log n}{\log\log n}\Bigr)\quad\text{for all }n\ge\exp(10^6).
\]

Lower bounds by a power $n^\theta$ with $\theta>1$ have been proved under hypotheses. Murata and Pomerance assume the generalized Riemann hypothesis for the fields $\Q(2^{1/j},e^{2\pi i/jk})$ \cite[Theorem~1]{MurataPomerance} and give no explicit bound for the exceptional set \cite[\S3]{FLS}. Murty and Wong \cite[Theorem~2]{MurtyWong} assume the $abc$ conjecture, and Banerjee \cite[Theorem~1]{Banerjee} a weak form of the quasi-$abc$ conjecture. Stewart conjectured that the cyclotomic factor $\Phi_n(a,b)$ of $a^n-b^n$ satisfies $P(\Phi_n(a,b))\gg\varphi(n)^2$ for all $n>2$ \cite[(11), p.~430]{Stewart77}. He noted that this holds whenever $\Phi_n(a,b)$ is squarefree, and related its square factors to Fermat quotients. A third kind of hypothesis bounds the power of $p$ dividing $a^{p-1}-1$. Murty and S\'eguin assume that $v_p(a^e-1)$ is bounded over the primes $p\nmid a$, where $e$ is the order of $a$ modulo $p$; by lifting the exponent this valuation is $v_p(a^{p-1}-1)$. Our proof is nearest to this third kind: \cref{thm:depth} below takes the place of the hypothesis, on average over the primes.

The proof goes through a counting inequality, \eqref{eq:count} below, which also gives the following two corollaries.

\begin{corollary}\label{cor:density}
Let $a>b\ge1$ be integers and let $f$ be a positive function on the positive integers with $f(n)\to\infty$. Then $P(a^n-b^n)\ge n^{3/2}/f(n)$ for all $n$ outside a set of asymptotic density zero, and $P(a^q-b^q)\ge q^{3/2}/(f(q)\log q)$ for all primes $q$ outside a set of relative density zero among the primes.
\end{corollary}

\begin{corollary}\label{cor:series}
Let $a>b\ge1$ be integers. For every real $c<1/2$ the series $\sum_{n\ge2}n^c/P(a^n-b^n)$ converges.
\end{corollary}

Ford, Luca and Shparlinski \cite[Theorem~1]{FLS} proved that the series
\[
\sum_{n\ge2}\frac{(\log n)^\alpha}{P(2^n-1)}
\]
converges for every $\alpha<1/2$; by \eqref{eq:stewart} it converges for every real $\alpha$, also with $a^n-b^n$ in place of $2^n-1$, which covers \cref{cor:series} for $c\le0$. The bound $c<1/2$ is the limit of our argument; see \cref{rem:limit}.

It suffices to prove \cref{thm:main}, \cref{cor:density} and \cref{cor:series} for coprime $a$ and $b$: if $g=\gcd(a,b)>1$, then
\[
a^n-b^n=g^n\bigl((a/g)^n-(b/g)^n\bigr),
\]
so $P(a^n-b^n)\ge P\bigl((a/g)^n-(b/g)^n\bigr)$. Since every prime modulo which $a/b$ has order $n$ divides $\Phi_n(a,b)$, and the proofs use $P(a^n-b^n)$ only through the largest such prime, all three hold with $P(\Phi_n(a,b))$ in place of $P(a^n-b^n)$.

\subsection{Fermat quotients on average}
The input is an unconditional bound for the power of $p$ dividing $r^{p-1}-1$, on average over the primes $p$ of a dyadic interval. For a rational number $r\ne0,\pm1$ let $H(r)$ be the larger of the absolute values of its numerator and denominator in lowest terms, and for a prime $p$ dividing neither, we shall call
\[
h_p(r)=v_p\bigl(r^{p-1}-1\bigr)
\]
the \emph{depth} of $p$ at base $r$. By Fermat's little theorem $h_p(r)\ge1$; $h_p(r)-1$ is the $p$-adic valuation of the Fermat quotient $(r^{p-1}-1)/p$, and $h_p(r)\ge2$ exactly when $p$ is a Wieferich prime to base $r$. For example $h_{1093}(2)=2$, and as $2$ has order $364$ modulo $1093$, the cyclotomic factor $\Phi_{364}(2,1)$ is divisible by $1093^2$.

\begin{theorem}\label{thm:depth}
Let $s\ge1$, let $r_1,\dots,r_s$ be multiplicatively independent positive rational numbers, and put $m=\sum_i\log H(r_i)$. We call a prime \emph{admissible} if it divides no numerator or denominator of the $r_i$, and for admissible $p$ put $h_p=\min_ih_p(r_i)$. For integers $Y\ge2$ and $S\ge1$ put $t=S/m$. Then, with both sums over admissible primes,
\begin{equation}\label{eq:depth-tail}
\sum_{\substack{Y<p\le2Y\\ h_p\ge S}}\log p\ll_sY\min\Bigl\{1,\ t^{-s/(s+1)}\bigl(1+\log(2+t)\bigr)^{1/(s+1)}\Bigr\},
\end{equation}
and for $0<\sigma<s/(s+1)$,
\begin{equation}\label{eq:depth-moment}
\sum_{Y<p\le2Y}\Bigl(\frac{h_p}{m}\Bigr)^{\sigma}\log p\ll_{s,\sigma}Y.
\end{equation}
The implied constants are effective and depend only on $s$, respectively on $s$ and $\sigma$.
\end{theorem}

For \cref{thm:main} we use only \eqref{eq:depth-tail} with $s=1$ and $r_1=a/b$. For one base \cref{thm:depth} gives the following, proved at the end of \cref{sec:depth}.

\begin{corollary}\label{cor:onebase}
Let $r\ne1$ be a positive rational number, and let $p$ run over the primes dividing neither its numerator nor its denominator. Uniformly in $r$, in real $T\ge1$ and in real $x\ge2$,
\begin{gather*}
\#\{p\le x:\ h_p(r)\ge T\log H(r)\}\ll\pi(x)\Bigl(\frac{\log(2+T)}T\Bigr)^{1/2},\\
\sum_{p\le x}h_p(r)\log p\ll x^{3/2}\log H(r).
\end{gather*}
\end{corollary}

In particular, for every $\delta>0$ there is a $C(\delta)\ge1$, independent of $r$, such that $h_p(r)<C(\delta)\log H(r)$ for all primes $p$ not dividing the numerator or denominator of $r$, outside a set with at most $\delta\pi(x)$ elements up to every $x\ge2$.

Much more is expected: heuristically, at an integer base $a\ge2$, $h_p(a)=1$ for all but about $\log\log x$ of the primes $p\le x$, and $h_p(a)\le2$ for all large $p$ \cite[\S1]{MurtySeguin}; at base $2$ the only primes known with $h_p(2)\ge2$ are $1093$ and $3511$. \Cref{thm:depth} has content only when $S/m$ is large, and says nothing at depth one or two: at $S=1$ the left side of \eqref{eq:depth-tail} is $\gg Y$ for large $Y$, since every admissible prime has $h_p\ge1$, so it counts neither Wieferich primes nor non-Wieferich primes, of which Bachmann's theorem below gives infinitely many at base $2$.

The moment bound \eqref{eq:depth-moment} follows from \eqref{eq:depth-tail} by summing over dyadic ranges of $S$. For $s\ge2$, $h_p\ge S$ means that all $s$ bases have depth at least $S$ at $p$, and the factor $t^{-1/2}$ of \eqref{eq:depth-tail} at $s=1$ becomes $t^{-s/(s+1)}$.

For a single prime, bounds for the depth come from linear forms in $p$-adic logarithms. Yamada \cite[Theorem~1.2]{Yamada}, refining Bugeaud and Laurent \cite{BugeaudLaurent}, proved that $h_p(r)\ll_rp/(\log p)^2$ for every integer $r$ with $|r|\ge2$. Stewart \cite[Theorem~1.2]{Stewart13}, using Yu's estimate for $p$-adic logarithmic forms \cite{Yu13}, proved that
\[
h_p(a/b)<p\exp\Bigl(-\frac{\log p}{52\log\log p}\Bigr)\log a
\]
for integers $a>b>0$ and primes $p\nmid ab$ larger than a constant depending on the number of distinct prime factors of $ab$. Bilu, Gun and Hong \cite[Theorem~1.4]{BiluGunHong} proved a bound of this shape with explicit constants for every algebraic base other than $0$ and the roots of unity, with the norm of the prime ideal in place of $p$. We bound the same depths on average over a dyadic interval. At a single prime the bounds above are the stronger, of size $p^{1-o(1)}$ for fixed $r$; on average ours is the stronger, as by \cref{cor:onebase} the mean depth over the primes $p\le x$ is $O(\sqrt x\log H(r))$. As $p^{h_p(r)}$ divides the numerator of $r^{p-1}-1$, whose absolute value is less than $H(r)^{p-1}$, the sum $\sum_{p\le x}h_p(r)\log p$ of \cref{cor:onebase} is trivially $O(x^2\log H(r)/\log x)$. At many bases at once, Bourgain, Ford, Konyagin and Shparlinski \cite[Lemma~15]{BFKS} bounded the number of primes $p\in(Q/2,Q]$ with $h_p(\ell)\ge2$ for every prime $\ell\le z$, and deduced that for every $\eta>0$ there is $\delta>0$ such that all but $O(Q^{1-\delta})$ primes $p\le Q$ have $h_p(\ell)=1$ for some $\ell\le(\log p)^{5/3+\eta}$ \cite[Theorem~4]{BFKS}.

\subsection{Outline of the proof}
If $P(a^n-b^n)$ is small, few primes can divide the cyclotomic factor $\Phi_n(a,b)$, so they must divide it to high powers. The observation is old: Stewart's squarefree case is the case of depth one, and Murty and S\'eguin use it with the depth bounded by a constant. For the largest prime power dividing $a^n-b^n$, depth is no obstacle, and Murty and Wong \cite[Theorem~1]{MurtyWong} proved unconditionally a lower bound $\gg_{a,b,\varepsilon}n^{2-\varepsilon}$ for it. Stewart's proof of \eqref{eq:stewart} \cite[\S5]{Stewart13} uses the observation for one $n$ at a time, with the depth of each prime bounded by $p^{1-o(1)}$ \cite[Lemma~4.3]{Stewart13}; with Yamada's bound in that place it gives $P(a^n-1)>Cn(\log n/\log\log n)^{1/2}$ for large $n$ \cite[p.~296, (1.11)]{Stewart13}. In \cref{sec:main} we follow his proof, with the average bound of \cref{thm:depth} in place of his bound at each prime. An average is enough because we sum over $n$, as Murata and Pomerance do under the generalized Riemann hypothesis, where they count primes and we add up their depths: a prime determines the order of $a/b$ modulo itself, so different $n$ use different primes.

In more detail, let $a>b\ge1$ be coprime and suppose that $P(a^n-b^n)<n^{3/2}$.
\begin{enumerate}[label=\textup{(\arabic*)},ref=\textup{(\arabic*)}]
\item The primitive prime divisors $p$ of $a^n-b^n$, those modulo which $a/b$ has order $n$, are $\equiv1\pmod n$ and lie below $n^{3/2}$. Apart from at most one prime dividing $n$ they make up $\Phi_n(a,b)$, each dividing it exactly $h_p(a/b)$ times (\cref{lem:cyclo}), and for large $n$ they account for at least $\frac12\varphi(n)\log a$ of $\log\Phi_n(a,b)$ (\cref{lem:threshold}).
\item Below $n^{3/2}$ there are too few primes $\equiv1\pmod n$ to account for this at depth one, so it has to come from large depths, and the $n\in(N,2N]$ with \mbox{$P(a^n-b^n)<n^{3/2}$} together need much depth from the primes below $(2N)^{3/2}$.
\item By \eqref{eq:depth-tail}, depth is rare on every dyadic interval: for $u>0$, the sum of $\log p$ over the primes of $(Y,2Y]$ with $h_p(a/b)\ge u\log a$ is $O(Yu^{-1/2}\log^{1/2}(2+u))$, and it follows that for large $N$ the $n\in(N,2N]$ whose primitive prime divisors all lie below $y$ satisfy $\sum\varphi(n)\ll y\sqrt N$ (\cref{lem:count}).
\end{enumerate}
The exponent $3/2$ is $1+s/(s+1)$ at $s=1$. We do not know whether the exponent $1/2$ of $t$ in \eqref{eq:depth-tail} at $s=1$ can be raised; \cref{rem:limit} says what a larger one would give, and where the argument stops.

\Cref{thm:depth} is proved with one integer. Matsusaka \cite{Matsusaka} proved that the finite zeta values $Z_{\mathcal A}(3)$ and $Z_{\mathcal A}(5)$ of Kaneko and Zagier are not both zero, and Bachmann \cite{Bachmann}, by Matsusaka's method, that $2^{p-1}\not\equiv1\pmod{p^2}$ for infinitely many primes $p$. We use the same principle: one nonzero determinant, divisible by a high power of every prime of a range, set against its size. What is different here is the matrix, and the shift by $p$ through which the primes act on it.

\looseness=-1 Our integer $\Delta$ is an interpolation determinant in the sense of Laurent \cite[\S6]{Laurent91}, \cite[\S\S4--6]{Laurent94}, namely a nonzero maximal minor of a matrix with integer entries. Its row at an integer site $x\in[-2Y,2Y)$ and order $j<S$ is, up to a factor that makes it integral, made of the numbers $g^x$, or $g^{x+1}$ if $x<0$, times Taylor coefficients of order $j$ at $x$ of polynomials, for $g$ among the products of powers of $r_1,\dots,r_s$. The point is the shift $x\mapsto x-p$. Since $g^x=g^{(x-p)+1}g^{p-1}$, a prime $p\in(Y,2Y]$ with $g^{p-1}\equiv1\pmod{p^S}$ for every $g$ makes each row at a site $x\in[0,p)$ congruent modulo $p^{S-j}$ to a combination of the rows at $x-p$. The matrix has nearly as many columns as rows, so a maximal minor omits few of these rows, and $p$ divides every such minor, $\Delta$ among them, at least $YS^2/4$ times. Every such prime of the interval acts on the same $\Delta$, as the primes do on the determinant that Cantor and Straus, and independently Rausch, introduced for Dobrowolski's theorem \cite[\S\S3.6.3 and 3.6.6]{Waldschmidt}. Comparing these powers of the primes with the size of $\Delta$ bounds the left side of \eqref{eq:depth-tail} by $O(Y(Bm/S+(\log d)/d))$, where $B$ bounds the exponents in the products $g$ and $d=(B+1)^s$ is their number, and the choice of $B$ gives \cref{thm:depth}. With the monomials $X^i$ as these polynomials the same proof still gives \cref{thm:main} and its corollaries; Matveev's polynomials \cite[\S9.2.1]{Waldschmidt}, which we use instead, are what make \cref{thm:depth} free of $Y$ (\cref{rem:monomials}).

\looseness=-1 \Cref{sec:cyclo} proves the facts about $\Phi_n(a,b)$ that we need, and \cref{sec:main} deduces \cref{thm:main}, \cref{cor:density} and \cref{cor:series} from \cref{thm:depth}. \Cref{sec:matveev,sec:depth} prove \cref{thm:depth} and do not depend on \cref{sec:cyclo,sec:main}, and \cref{sec:lehmer} extends \cref{thm:depth} at $s=1$ to quadratic bases of norm $1$ and \cref{thm:main} to Lucas and Lehmer numbers.

\section{Cyclotomic values}\label{sec:cyclo}

In this section and the next, $a>b\ge1$ are coprime integers and $r=a/b$. We show that for all $n$ beyond an absolute constant $n_1$ the primitive prime divisors of $a^n-b^n$ account for at least $\frac12\varphi(n)\log a$ of $\log\Phi_n(a,b)$, each with multiplicity equal to its depth. For a prime $p\nmid ab$ let $\ord_p(r)$ be the order of $ab^{-1}$ in $(\Z/p\Z)^\times$; as $p\nmid b$, we have $h_p(r)=v_p(a^{p-1}-b^{p-1})$. Let $\Phi_n(x,y)=y^{\varphi(n)}\Phi_n(x/y)$ be the homogeneous cyclotomic polynomial, so that $x^n-y^n=\prod_{e\mid n}\Phi_e(x,y)$, and let
\[
\cP_n=\{p\text{ prime}:\ p\nmid ab,\ \ord_p(r)=n\}
\]
be the set of primitive prime divisors of $a^n-b^n$. A prime dividing $ab$ divides no $a^n-b^n$, and every other prime has exactly one order, so the sets $\cP_n$ are pairwise disjoint. We write $\omega(n)$ for the number of distinct prime factors of $n$, and use twice the elementary fact that if $u\ne w$ are integers, $p$ is a prime dividing $u-w$ but not $uw$, and $k\ge1$ is an integer not divisible by $p$, then
\begin{equation}\label{eq:unit-quotient}
\frac{u^k-w^k}{u-w}=\sum_{l<k}u^{k-1-l}w^l\equiv ku^{k-1}\not\equiv0\pmod p.
\end{equation}

\needspace{4\baselineskip}
\begin{lemma}\label{lem:cyclo}
Let $n\ge3$.
\begin{enumerate}
\item\label{lem:cyclo:a} Every prime $p$ dividing $\Phi_n(a,b)$ is prime to $ab$, and $n/\ord_p(r)$ is a power of $p$. In particular $p\in\cP_n$ if $p\nmid n$, while if $p\mid n$ then $p=P(n)$ and $p^2\nmid\Phi_n(a,b)$.
\item\label{lem:cyclo:b} Every $p\in\cP_n$ satisfies $p\equiv1\pmod n$ and $v_p(\Phi_n(a,b))=v_p(a^n-b^n)=h_p(r)$.
\item\label{lem:cyclo:c} $\log\Phi_n(a,b)\ge\bigl(\varphi(n)-2^{\omega(n)-1}\bigr)\log a$.
\end{enumerate}
Consequently $\Phi_n(a,b)=N_n\prod_{p\in\cP_n}p^{h_p(r)}$ with $N_n\in\{1,P(n)\}$, and
\begin{equation}\label{eq:primitive-weight}
\sum_{p\in\cP_n}h_p(r)\log p\ge\bigl(\varphi(n)-2^{\omega(n)-1}\bigr)\log a-\log n.
\end{equation}
\end{lemma}

Parts \ref{lem:cyclo:a} and \ref{lem:cyclo:b} are classical (see \cite[pp.~292--293 and \S6]{Stewart13} and \cite[p.~436 and Lemma~6]{Stewart77}); we include the short proof. The case $n=2$ is excluded: $\Phi_2(3,1)=4$.

\begin{proof}
\ref{lem:cyclo:a} For $n\ge2$ the form $\Phi_n(x,y)$ has coefficient $1$ at $x^{\varphi(n)}$ and at $y^{\varphi(n)}$, so a common prime factor of $a$ and $\Phi_n(a,b)$ would divide $b$, and likewise with $a$ and $b$ exchanged. Let $\delta=\ord_p(r)$; then $\delta\mid n$, since $p$ divides $\Phi_n(a,b)$ and hence $a^n-b^n$. Let $\ell$ be a prime dividing $n/\delta$, and put $u=a^{n/\ell}$, $w=b^{n/\ell}$. In $\Z[x,y]$, $\Phi_n(x,y)$ is one of the factors of
\[
\frac{x^n-y^n}{x^{n/\ell}-y^{n/\ell}}=\prod_{e\mid n,\ e\nmid n/\ell}\Phi_e(x,y),
\]
so $p$ divides $(u^\ell-w^\ell)/(u-w)$. As $\delta\mid n/\ell$, $p$ divides $u-w$, and \eqref{eq:unit-quotient} forces $\ell=p$. Hence $n=\delta p^k$ for some $k\ge0$. If $p\nmid n$ then $\delta=n$. If $p\mid n$, then $k\ge1$, and every other prime factor of $n$ divides $\delta$, which divides $p-1$; so $p=P(n)$. In that case we take $\ell=p$ above, and it remains to see that $Q=(u^p-w^p)/(u-w)$ is not divisible by $p^2$. If $p$ is odd, write $w=u+c$ with $p\mid c$; then
\[
Q=\sum_{l<p}u^{p-1-l}(u+c)^l\equiv pu^{p-1}+\frac{p(p-1)}2\,cu^{p-2}\equiv pu^{p-1}\pmod{p^2}.
\]
If $p=2$, then $n$ is a power of $2$ and $n\ge4$, so $u$ and $w$ are odd squares, $u\equiv w\equiv1\pmod 8$, and $Q=u+w\equiv2\pmod 8$.

\ref{lem:cyclo:b} Since $\ord_p(r)=n$ divides $p-1$, $p\equiv1\pmod n$. For $e\mid n$ with $e<n$, $p$ does not divide $a^e-b^e$, hence not $\Phi_e(a,b)$; so $v_p(a^n-b^n)=v_p(\Phi_n(a,b))$. Applying \eqref{eq:unit-quotient} with $u=a^n$, $w=b^n$ and $k=(p-1)/n<p$ gives $v_p(a^{p-1}-b^{p-1})=v_p(a^n-b^n)$.

\ref{lem:cyclo:c} M\"obius inversion of $x^n-1=\prod_{e\mid n}\Phi_e(x)$ gives $\Phi_n(x)=\prod_{e\mid n}(x^e-1)^{\mu(n/e)}$. At $x=r>1$ every factor is positive, and since $\sum_{e\mid n}\mu(n/e)e=\varphi(n)$,
\[
\log\Phi_n(a,b)=\varphi(n)\log a+\sum_{e\mid n}\mu(n/e)\log\Bigl(1-\Bigl(\frac ba\Bigr)^e\Bigr).
\]
As $(b/a)^e\le1-1/a$, each logarithm in the sum lies in $[-\log a,0)$. So only the divisors $e$ with $\mu(n/e)=1$ lower the value, each by at most $\log a$, and for $n>1$ there are $2^{\omega(n)-1}$ of them.

For the factorization, the primes of $\Phi_n(a,b)$ not dividing $n$ lie in $\cP_n$ by \ref{lem:cyclo:a}, and each $p\in\cP_n$ divides $\Phi_n(a,b)$ exactly $h_p(r)$ times by \ref{lem:cyclo:b}; it does not divide $n$, as $p>n$. Among the primes dividing $n$, only $P(n)$ can divide $\Phi_n(a,b)$, and only once. Then \eqref{eq:primitive-weight} follows from \ref{lem:cyclo:c} and $N_n\le n$.
\end{proof}

\needspace{4\baselineskip}
\begin{lemma}\label{lem:threshold}
There is an absolute constant $n_1\ge16$ such that for all coprime integers $a>b\ge1$ and all $n\ge n_1$,
\begin{equation}\label{eq:half}
\sum_{p\in\cP_n}h_p(r)\log p\ge\frac12\varphi(n)\log a.
\end{equation}
In particular $\cP_n$ is not empty. Every $p\in\cP_n$, for any $n\ge3$, satisfies $p>n$ and $h_p(r)\log p<n\log a$.
\end{lemma}

\begin{proof}
Each prime $p\ge17$ has $2\le p^{1/4}$, and there are six primes below $17$, so $2^{\omega(n)}\le64n^{1/4}$. Also $\varphi(n)\ge\sqrt{n/2}$, since $\varphi(p^k)\ge p^{k/2}$ for odd primes $p$ and $\varphi(2^k)\ge2^{k/2}/\sqrt2$. Hence $(\frac12\varphi(n)-2^{\omega(n)-1})\log2\ge\log n$ for all $n$ beyond an absolute constant $n_1$, and as $\log a\ge\log2$, \eqref{eq:primitive-weight} gives \eqref{eq:half}. A prime $p\in\cP_n$ is $\equiv1\pmod n$, and $p^{h_p(r)}$ divides $a^n-b^n<a^n$ by \cref{lem:cyclo}\ref{lem:cyclo:b}.
\end{proof}

\section{Proof of \texorpdfstring{\cref{thm:main}}{Theorem 1.1}}\label{sec:main}

The argument is that of \cite[\S5]{Stewart13} and, for $b=1$, of \cite[Theorem~1.1]{MurtySeguin}.

Keep the notation of \cref{sec:cyclo}, and let $n_1$ be as in \cref{lem:threshold}. For $n\ge n_1$ let $P_*(n)$ be the largest element of $\cP_n$; then $P_*(n)\le P(a^n-b^n)$. In this section the constants implied by $\ll$ and $O$ are absolute. \Cref{thm:depth} with $s=1$, $r_1=a/b$ (so $m=\log a$, and the admissible primes are those not dividing $ab$) gives
\begin{equation}\label{eq:tail-one}
\sum_{\substack{Y<p\le2Y,\ p\nmid ab\\ h_p(r)\ge S}}\log p\ll Y\varrho\Bigl(\frac Sm\Bigr)\qquad\text{for all integers }Y\ge2,\ S\ge1,
\end{equation}
where $\varrho(t)=\min\{1,((1+\log(2+t))/t)^{1/2}\}$. The function $\varrho$ is nonincreasing on $t>0$.

\needspace{4\baselineskip}
\begin{lemma}\label{lem:count}
There is an absolute constant $C_1$ such that for all coprime integers $a>b\ge1$ and all real $N\ge n_1$ and $y>0$,
\begin{equation}\label{eq:count}
\sum_{\substack{N<n\le2N\\ P_*(n)\le y}}\varphi(n)\le C_1\,y\sqrt N.
\end{equation}
\end{lemma}

\begin{proof}
We bound the total depth of the primes up to $y$, truncated at a level $\Lambda$, and set it against \eqref{eq:half} summed over the $n$ in \eqref{eq:count}. For a prime $p\nmid ab$ put $z_p=h_p(r)/m$, and for real $u>0$ and $y\ge2$ let $\Theta_y(u)$ be the sum of $\log p$ over the primes $3\le p\le y$, $p\nmid ab$, with $z_p\ge u$. As $h_p(r)$ is an integer, $z_p\ge u$ exactly when $h_p(r)\ge S$ with $S=\lceil um\rceil$, and $S/m\ge u$. The intervals $(2^i,2^{i+1}]$ with $i\ge1$ and $2^i<y$ cover the odd primes up to $y$, so \eqref{eq:tail-one} and the monotonicity of $\varrho$ give $\Theta_y(u)\ll y\varrho(u)$. For $\Lambda\ge1$, writing $\min\{z,\Lambda\}=\int_0^\Lambda\mathbf 1[z\ge u]\,du$,
\begin{equation}\label{eq:layer}
\begin{split}
\sum_{\substack{3\le p\le y\\ p\nmid ab}}\min\{z_p,\Lambda\}\log p&=\int_0^\Lambda\Theta_y(u)\,du\ll y\Bigl(1+\int_1^\Lambda\Bigl(\frac{1+\log(2+\Lambda)}u\Bigr)^{1/2}du\Bigr)\\
&\ll y\bigl(\Lambda(1+\log(2+\Lambda))\bigr)^{1/2}.
\end{split}
\end{equation}

Now let $N\ge n_1$ and $\Lambda=2N/\log N$. If $y\le N$, the left side of \eqref{eq:count} is empty, as $P_*(n)>n$ by \cref{lem:threshold}; so let $y>N$. For $n\in(N,2N]$ and $p\in\cP_n$, \cref{lem:threshold} gives $p>n>N$ and $z_p\log p<n\le2N$, so $z_p<\Lambda$ and $p\ge3$. If moreover $P_*(n)\le y$, then all of $\cP_n$ lies in $[3,y]$, and \eqref{eq:half} reads $\sum_{p\in\cP_n}\min\{z_p,\Lambda\}\log p\ge\frac12\varphi(n)$. The sets $\cP_n$ are disjoint, so summing over these $n$ and using \eqref{eq:layer} gives
\[
\sum_{\substack{N<n\le2N\\ P_*(n)\le y}}\varphi(n)\ll y\bigl(\Lambda(1+\log(2+\Lambda))\bigr)^{1/2}\ll y\sqrt N,
\]
since $N\ge16$ gives $1+\log(2+\Lambda)\ll\log N$, and $\Lambda\log N=2N$.
\end{proof}

We also use $\varphi(n)\gg n/\log\log n$ for $n\ge16$ \cite[Theorem~15]{RosserSchoenfeld}. For $x\ge1$, the dyadic intervals $(x/2^k,x/2^{k-1}]$ with $k\ge1$ and $x/2^k\ge n_1$ cover all but fewer than $2n_1$ of the integers $n\le x$.

\begin{proof}[Proof of \cref{thm:main}]
Let $0<\varepsilon<1/2$ and let $N\ge n_1$ be real. If \mbox{$n\in(N,2N]$} and $P(a^n-b^n)<n^{3/2-\varepsilon}$, then $P_*(n)<(2N)^{3/2-\varepsilon}\le2^{3/2}N^{3/2-\varepsilon}$ and \mbox{$\varphi(n)\gg N/\log\log N$}, so by \eqref{eq:count} the number of such $n$ is $O(N^{1-\varepsilon}\log\log N)$. For primes $q\in(N,2N]$ we have $\varphi(q)=q-1\ge N/2$, and the number of those with \mbox{$P(a^q-b^q)<q^{3/2-\varepsilon}$} is $O(N^{1-\varepsilon})$. Summing over these dyadic intervals, where \mbox{$(x/2^k)^{1-\varepsilon}\le x^{1-\varepsilon}2^{-k/2}$}, and adding the fewer than $2n_1$ integers they omit gives both bounds of \cref{thm:main}, as $x^{1-\varepsilon}\log\log x\gg1$ for $x\ge3$.
\end{proof}

\begin{proof}[Proof of \cref{cor:density}]
Let $f$ be a positive function on the positive integers with $f(n)\to\infty$. For real $N\ge n_1$ let $\cE_N$ be the set of $n\in(N,2N]$ with \mbox{$P(a^n-b^n)<n^{3/2}/f(n)$}, and let $F_N$ be the least value of $f$ on $(N,2N]$; then $F_N\to\infty$. Every $n\in\cE_N$ has $P_*(n)<y=(2N)^{3/2}/F_N$. Since $n/\varphi(n)=\sum_{e\mid n}\mu(e)^2/\varphi(e)$, we have $\sum_{n\le z}n/\varphi(n)\le z\sum_e\mu(e)^2/(e\varphi(e))\ll z$, and the Cauchy--Schwarz inequality with \eqref{eq:count} gives
\[
|\cE_N|^2\le\sum_{n\in\cE_N}\frac{\varphi(n)}n\sum_{N<n\le2N}\frac n{\varphi(n)}\ll\frac{y\sqrt N}N\cdot N\ll\frac{N^2}{F_N}.
\]
So $|\cE_N|=o(N)$, and summing over the dyadic intervals shows that the exceptional $n\le x$ number $o(x)$. For primes, let $\cE'_N$ be the set of primes $q\in(N,2N]$ with $P(a^q-b^q)<q^{3/2}/(f(q)\log q)$, and $F'_N$ the least value of $f$ at the primes of $(N,2N]$. Then $P_*(q)<(2N)^{3/2}/(F'_N\log N)$ and $\varphi(q)\ge N/2$ for $q\in\cE'_N$, so \eqref{eq:count} gives $|\cE'_N|\ll N/(F'_N\log N)$. Of the dyadic intervals, those $(N,2N]$ with $N\ge\sqrt x$ have $\log N\ge\frac12\log x$, so they contribute $o(x/\log x)$ exceptional primes, as $F'_N\to\infty$. The other intervals lie below $2\sqrt x$ and hold $O(\sqrt x)$ primes, and the dyadic intervals omit fewer than $2n_1$ integers, so the exceptional primes $q\le x$ number $o(x/\log x)$.
\end{proof}

\begin{proof}[Proof of \cref{cor:series}]
For real $N\ge n_1$ and $y>0$ let $A_N(y)$ be the number of $n\in(N,2N]$ with $P(a^n-b^n)\le y$. Then $A_N(y)=0$ for $y\le N$ by \cref{lem:threshold}, because \mbox{$P(a^n-b^n)\ge P_*(n)>n$}; $A_N(y)\le N+1$; and \mbox{$A_N(y)\ll y\log\log N/\sqrt N$} by \eqref{eq:count} and \mbox{$\varphi(n)\gg N/\log\log N$}. Since \mbox{$1/P(a^n-b^n)=\int_{P(a^n-b^n)}^\infty y^{-2}\,dy$},
\begin{align*}
\sum_{N<n\le2N}\frac1{P(a^n-b^n)}=\int_0^\infty\frac{A_N(y)}{y^2}\,dy&\ll\frac{\log\log N}{\sqrt N}\int_N^{N^2}\frac{dy}y+\int_{N^2}^\infty\frac{N+1}{y^2}\,dy\\
&\ll\frac{\log N\log\log N}{\sqrt N}.
\end{align*}
For $0\le c<1/2$ the terms with $n\in(N,2N]$ therefore contribute
\[
O_c(N^{c-1/2}\log N\log\log N)
\]
to the series, and summing over $N=2^k\ge n_1$ shows that it converges. For $c<0$ the series is dominated by the case $c=0$.
\end{proof}

\needspace{4\baselineskip}
\begin{remark}\label{rem:limit}
The argument stops at the exponent $2$ in the bound for $P(a^n-b^n)$. Every admissible prime has depth at least $1$, so $z_p\ge1/m$. Fix $a$ and $b$ and let $y\asymp N^2$. Whatever bound for the depths is used, the left side of \eqref{eq:layer} is then at least $\min\{1/m,\Lambda\}$ times the sum of $\log p$ over the primes $3\le p\le y$ not dividing $ab$, which is $\gg_{a,b}y$ as $N\to\infty$. So no improvement of \cref{thm:depth} lets this argument bound the number of $n\in(N,2N]$ with $P_*(n)\le y$ by less than a constant times $y/N$, depending on $a$ and $b$. This argument cannot reach $P(a^n-b^n)\ge n^2$ for almost all $n$, the exponent of Stewart's conjecture and of the bounds under the $abc$ conjecture. Heuristically, that is also where depth stops being forced: above $n^2$ there are enough primes $\equiv1\pmod n$ to account for $\log\Phi_n(a,b)$ at depth one. Below $n^2$, the exponent $3/2$ comes from the exponent $s/(s+1)=1/2$ in \eqref{eq:depth-tail}, and only $s=1$ is available for a single base $a/b$. An exponent $\theta<1$ there, with any power of $1+\log(2+t)$, would give by the same proof $P(a^n-b^n)\ge n^{1+\theta-\varepsilon}$ for all $n\le x$ outside $O(x^{1-\varepsilon}(\log x)^{A})$ integers, for $0<\varepsilon<\theta$. Here $A$ and the implied constant depend on $\theta$ and on that power. Exponents $\theta\ge1$ give no exponent beyond $2$. In \cref{cor:series} the bound $c<1/2$ is the limit of the argument: values $P(a^n-b^n)=P_*(n)\asymp n^{3/2}$ are compatible with \eqref{eq:count}, and for them $\sum_nn^{1/2}/P(a^n-b^n)$ diverges.
\end{remark}

\section{Matveev's polynomials}\label{sec:matveev}

The determinant of \cref{sec:depth} is built from Taylor coefficients of polynomials at integers. For the archimedean bound we want each coefficient to be small, and for the arithmetic we want it to be an integer after a scaling that is prime to the primes of the dyadic interval. The polynomials $\binom Xi$ fail the second requirement once $i$ passes the primes in question: already the coefficient of $X$ in $\binom Xi$ is $(-1)^{i-1}/i$. Following Matveev's refinement of Fel'dman's polynomials, as presented by Waldschmidt \cite[\S9.2.1]{Waldschmidt}, we split the degree into blocks of a fixed length $k$.

For integers $k\ge1$ and $i\ge0$ put
\[
F_{k,i}(X)=\binom Xk^{\lfloor i/k\rfloor}\binom X{i-k\lfloor i/k\rfloor}\in\Q[X],\qquad L_k=\lcm(1,2,\dots,k).
\]
The polynomial $F_{k,i}$ has degree $i$, so $F_{k,0},\dots,F_{k,K-1}$ form a basis of the polynomials of degree less than $K$, for every $K\ge1$. With Waldschmidt's notation $\delta_k(z;i)$ for Matveev's polynomials, $F_{k,i}(X)=(-1)^i\delta_k(-X;i)$.

\begin{lemma}\label{lem:matveev}
Let $k\ge1$ and $i\ge0$ be integers, and $x$ an integer.
\begin{enumerate}
\item\label{lem:matveev:a} The polynomial $F_{k,i}(x+L_kU)$ has integer coefficients.
\item\label{lem:matveev:b} If $Y\ge k$ is real and $|x|\le2Y$, then for every $j\ge0$ the coefficient \mbox{$[U^j]F_{k,i}(x+L_kU)$} of $U^j$ in $F_{k,i}(x+L_kU)$ satisfies
\[
\bigl|[U^j]F_{k,i}(x+L_kU)\bigr|\le L_k^{\,j}\Bigl(\frac{(3Y)^k}{k!}\Bigr)^{\lfloor i/k\rfloor+1}.
\]
\end{enumerate}
\end{lemma}

\begin{proof}
\ref{lem:matveev:a} This is Matveev's lemma \cite[Lemma~9.8]{Waldschmidt}, and the proof is short. By Vandermonde's identity $\binom{x+L_kU}l=\sum_{v\le l}\binom x{l-v}\binom{L_kU}v$, the numbers $\binom x{l-v}$ are integers, and for $1\le v\le l\le k$
\[
\binom{L_kU}v=\frac{L_kU}v\prod_{w=1}^{v-1}\Bigl(\frac{L_kU}w-1\Bigr)\in\Z[U].
\]
\ref{lem:matveev:b} We have $[U^j]F_{k,i}(x+L_kU)=L_k^j[U^j]F_{k,i}(x+U)$, and by Cauchy's estimate the coefficient on the right is at most the maximum of $|F_{k,i}(x+U)|$ on $|U|=1$. There, for $l\le k$,
\[
\Bigl|\binom{x+U}l\Bigr|\le\frac1{l!}\prod_{v<l}(|x|+1+v)\le\frac{(2Y+l)^l}{l!}\le\frac{(3Y)^l}{l!}\le\frac{(3Y)^k}{k!},
\]
the last step because $(3Y)^l/l!$ increases with $l$ for $l<3Y$. The product $F_{k,i}$ has $\lfloor i/k\rfloor+1$ such factors.
\end{proof}

\section{Proof of \texorpdfstring{\cref{thm:depth}}{Theorem 1.4}}\label{sec:depth}

Let $s$, $r_1,\dots,r_s$, $m$ and $h_p$ be as in \cref{thm:depth}. Replacing $r_\nu$ by $1/r_\nu$ changes neither the multiplicative independence, nor $H(r_\nu)$, nor $h_p(r_\nu)$, since
\[
r^{-(p-1)}-1=-r^{-(p-1)}(r^{p-1}-1)
\]
with $r$ a unit at $p$. So we assume that $r_\nu=\alpha_\nu/\beta_\nu$ with coprime integers $\alpha_\nu>\beta_\nu\ge1$ for $1\le\nu\le s$. Put $\alpha=\alpha_1\cdots\alpha_s$ and $\beta=\beta_1\cdots\beta_s$; then $m=\log\alpha$, and a prime is admissible when it divides neither $\alpha$ nor $\beta$. For integers $Y\ge2$ and $S\ge1$ let
\[
w(Y,S)=\sum_{\substack{Y<p\le2Y,\ p\text{ admissible}\\ h_p\ge S}}\log p.
\]
The heart of the proof is the following inequality, in which an auxiliary integer $B$ is still free.

\needspace{4\baselineskip}
\begin{proposition}\label{prop:main}
Let $Y\ge2$, $S\ge1$ and $B\ge1$ be integers, put $d=(B+1)^s$, and assume
\begin{equation}\label{eq:d-range}
4\le d\le Y/8.
\end{equation}
Then, with an absolute implied constant,
\begin{equation}\label{eq:main-ineq}
\frac{w(Y,S)}Y\ll\frac{Bm}S+\frac{1+\log d}d.
\end{equation}
\end{proposition}

\subsection{The integer}\label{sec:depth:integer}
Let $G$ be the set of the $d$ numbers $g=r_1^{b_1}\cdots r_s^{b_s}$ with $0\le b_\nu\le B$; they are distinct because the $r_\nu$ are multiplicatively independent. We call the integers $x\in[-2Y,-1]$ \emph{sources} and the integers $x\in[0,2Y-1]$ \emph{targets}, and put $x^*=x+1$ at a source and $x^*=x$ at a target, so that $|x^*|\le2Y-1$ at every site. Put
\[
A=\Bigl\lfloor\frac{2S(2Y-d+1)-1}d\Bigr\rfloor,\qquad K=A+1,\qquad W=dK,\qquad k=\Bigl\lceil\frac KS\Bigr\rceil,
\]
$L=\lcm(1,\dots,k)$ and $F_i=F_{k,i}$. Here $A$ is the largest degree that the zero count in \cref{lem:rank} allows, $k$ makes each $F_i$ with $i<K$ a product of at most $S$ binomial coefficients, and the condition $d\le Y/8$ in \eqref{eq:d-range} makes the fewer than $2Sd$ rows omitted by a maximal minor cost less than half of the valuation $pS(S+1)/2$ counted at a prime $p\in(Y,2Y]$ in the proof of \cref{lem:local}. Let $M$ be the matrix with the $4SY$ rows $(x,j)$, for $x$ a source or a target and $0\le j<S$, the $W$ columns $(g,i)$, for $g\in G$ and $0\le i<K$, and entries
\[
M_{(x,j),(g,i)}=\gamma_x\,g^{x^*}\,[U^j]F_i(x+LU),\qquad
\gamma_x=\begin{cases}\alpha^{-Bx^*},&x\text{ a source},\\[2pt] \beta^{Bx},&x\text{ a target}.\end{cases}
\]
Thus the row $(x,j)$ sends a family $(Q_g)_{g\in G}$ of polynomials of degree less than $K$, written in the basis $F_0,\dots,F_{K-1}$, to $\gamma_xL^j$ times the coefficient of $(X-x)^j$ in $\sum_gg^{x^*}Q_g(X)$: only the polynomial factor is expanded at $x$, and the exponential factor is held at $g^{x^*}$. The scalings $\gamma_x$ clear the denominators of the $g^{x^*}$.

From
\[
2S(2Y-d+1)-d\le dA\le2S(2Y-d+1)-1
\]
we get $4SY-2S(d-1)\le W\le4SY$, and with \eqref{eq:d-range},
\begin{equation}\label{eq:sizes}
3SY\le W\le4SY,\enspace 4SY-W<2Sd,\enspace \frac{3Y}d\le k\le Y,\enspace kS<K+S\le\frac{33SY}{8d}.
\end{equation}
Indeed $K=W/d$ lies between $3SY/d$ and $4SY/d\le SY$, so $3Y/d\le K/S\le k\le Y$ as $Y$ is an integer, and $S\le SY/(8d)$.

\needspace{4\baselineskip}
\begin{lemma}\label{lem:rank}
The matrix $M$ has rank $W$, and its entries are integers with
\[
\log|M_{(x,j),(g,i)}|\le2YBm+\frac{33SY}{8d}\bigl(2.04+\log d\bigr)
\]
whenever they are nonzero.
\end{lemma}

\begin{proof}
A linear relation among the columns is a family of polynomials $Q_g$ of degree at most $A$, not all zero, such that for every site $x$ the polynomial $\sum_gg^{x^*}Q_g(X)$ vanishes to order at least $S$ at $X=x$. Let $G'$ be the set of $g$ with $Q_g\ne0$, of size $d'\le d$, and put
\[
R(X)=\det\bigl(g^eQ_g(X+e)\bigr)_{0\le e<d',\ g\in G'}.
\]
The coefficient of $X^{\sum_g\deg Q_g}$ in $R$ is the product of the leading coefficients of the $Q_g$ times the Vandermonde determinant $\det(g^e)$, which is not zero as the $g$ are distinct; so $R\ne0$, and $\deg R\le d'A$. Let $x$ be a target with $x+d'-1\le2Y-1$. Multiplying the column $g$ by $g^x$ and then replacing one column by the sum of all columns gives a column with entries $\sum_gg^{x+e}Q_g(X+e)$, and the $e$-th of these vanishes to order $S$ at $X=x$ because $x+e$ is a target. So $R$ vanishes to order $S$ at $x$. The same holds at a source $x$ with $x+d'-1\le-1$, multiplying the column $g$ by $g^{x+1}$. These are $2(2Y-d'+1)$ distinct points, while
\[
d'A\le\frac{d'}d\bigl(2S(2Y-d+1)-1\bigr)<2S(2Y-d+1)\le2S(2Y-d'+1),
\]
so $R$ has more zeros than its degree, a contradiction.

For $g=r_1^{b_1}\cdots r_s^{b_s}$ and a source $x$ we have $\gamma_xg^{x^*}=\prod_\nu\alpha_\nu^{(B-b_\nu)|x^*|}\beta_\nu^{b_\nu|x^*|}$, and at a target $\gamma_xg^{x}=\prod_\nu\alpha_\nu^{b_\nu x}\beta_\nu^{(B-b_\nu)x}$. Both are positive integers at most $\alpha^{B|x^*|}\le e^{2YBm}$. The factor $[U^j]F_i(x+LU)$ is an integer by \cref{lem:matveev}\ref{lem:matveev:a}. By \cref{lem:matveev}\ref{lem:matveev:b}, which applies as $k\le Y$ and $|x|\le2Y$, and by $\lfloor i/k\rfloor+1\le S$ (as $i<K\le kS$), the logarithm of its absolute value, when nonzero, is at most
\[
j\log L+S\log\frac{(3Y)^k}{k!}\le1.04\,kS+kS\log\frac{3eY}k\le kS\,(2.04+\log d),
\]
where $\log L=\psi(k)$, with $\psi$ Chebyshev's function, $\psi(k)<1.04k$ by Rosser and Schoenfeld \cite[Theorem~12]{RosserSchoenfeld}, $k!\ge(k/e)^k$ and $k\ge3Y/d$. With $kS\le33SY/(8d)$ from \eqref{eq:sizes} this proves the bound.
\end{proof}

By \cref{lem:rank} some $W$ rows of $M$ are linearly independent. Fix such a choice, and let $\Delta$ be the determinant of the corresponding square submatrix; it is a nonzero integer.

\subsection{Primes of large depth}\label{sec:depth:local}

\begin{lemma}\label{lem:local}
Let $p\in(Y,2Y]$ be an admissible prime with $h_p\ge S$. Then every $W\times W$ minor of $M$ is divisible by $p^{\lceil YS^2/4\rceil}$. In particular $v_p(\Delta)\ge YS^2/4$.
\end{lemma}

\begin{proof}
We work over $\Zp$. As $h_p(r_\nu)\ge S$ for every $\nu$, each $g\in G$ satisfies \mbox{$g^{p-1}=1+p^S\eta_g$} with $\eta_g\in\Zp$. Let $x$ be a target with $x<p$. Then $x-p\in[-p,-1]$ is a source, because $p\le2Y$, and $x^*=x=(x-p)^*+p-1$. Since $p>Y\ge k$, the prime $p$ does not divide $L$, and $\varpi=p/L\in\Zp$ has $v_p(\varpi)=1$. Write $F_i(x-p+LV)=\sum_lc_{i,l}V^l$, with $c_{i,l}\in\Z$ by \cref{lem:matveev}\ref{lem:matveev:a}. Then $F_i(x+LU)=F_i\bigl(x-p+L(U+\varpi)\bigr)$, so
\[
[U^j]F_i(x+LU)=\sum_{l\ge j}\binom lj\varpi^{l-j}c_{i,l}\equiv\sum_{l=j}^{S-1}\binom lj\varpi^{l-j}c_{i,l}\pmod{p^{S-j}}.
\]
Multiplying by $\gamma_xg^x=\gamma_xg^{x-p+1}(1+p^S\eta_g)$, and noting that $u_x=\gamma_x/\gamma_{x-p}$ is a unit at $p$ because $p$ is admissible, we find that the row $(x,j)$ of $M$ satisfies
\[
\text{row}(x,j)\equiv u_x\sum_{l=j}^{S-1}\binom lj\varpi^{l-j}\,\text{row}(x-p,l)\pmod{p^{S-j}}
\]
as vectors in $\Zp^W$. Let $T$ be the square matrix of size $4SY$ whose only nonzero entries are $u_x\binom lj\varpi^{l-j}$ in row $(x,j)$ and column $(x-p,l)$, for targets $x<p$ and $j\le l<S$. Its nonzero entries lie in rows of targets and columns of sources, so $T^2=0$, and $E=I-T$ has the inverse $I+T$; both have entries in $\Zp$, so passing from $M$ to $EM$ is a sequence of row operations with coefficients in $\Zp$. In $EM$ the row $(x,j)$ is divisible by $p^{S-j}$ for every target $x<p$ and every $j<S$, and the other rows are those of $M$. By the Cauchy--Binet formula applied to $M=(I+T)(EM)$, every $W\times W$ minor of $M$ is a $\Zp$-linear combination of $W\times W$ minors of $EM$. Such a minor omits $4SY-W$ rows, and each omitted row lowers the sum $\sum_{x<p,\,j<S}(S-j)=pS(S+1)/2$ by at most $S$. So every $W\times W$ minor of $M$ has valuation at least
\[
\frac{pS(S+1)}2-S(4SY-W)>\frac{pS^2}2-2S^2d\ge\frac{YS^2}2-\frac{YS^2}4=\frac{YS^2}4,
\]
using \eqref{eq:sizes}, $p>Y$ and $d\le Y/8$.
\end{proof}

\subsection{Proof of \texorpdfstring{\cref{prop:main}}{Proposition 5.1}}
By \cref{lem:local}, $\log|\Delta|\ge\frac14YS^2\,w(Y,S)$. By Hadamard's inequality, each of the $W$ rows of $\Delta$ having Euclidean norm at most $\sqrt W$ times its largest absolute entry, \cref{lem:rank} and $W\le4SY$ give
\begin{align*}
\log|\Delta|&\le\frac W2\log W+W\Bigl(2YBm+\frac{33SY}{8d}(2.04+\log d)\Bigr)\\
&\ll SY\log(4SY)+SY^2Bm+\frac{S^2Y^2}d(1+\log d).
\end{align*}
Dividing by $\frac14YS^2\cdot Y$,
\[
\frac{w(Y,S)}Y\ll\frac{\log(4SY)}{SY}+\frac{Bm}S+\frac{1+\log d}d,
\]
with absolute implied constants. The function $u\mapsto\log(4u)/u$ decreases for $u\ge1$, and $SY\ge8d$, so the first term is at most $\log(32d)/d\ll(1+\log d)/d$. This proves \eqref{eq:main-ineq}.

\begin{remark}[Monomials]\label{rem:monomials}
With the monomials $X^i$ in place of the $F_i$ no scaling is needed, since their Taylor coefficients at integers are integers, and the same proof gives \eqref{eq:main-ineq} with $\log(4Y)/d$ in place of $(1+\log d)/d$. This already suffices for \cref{thm:main} and its corollaries: \eqref{eq:count} is trivial for $y\ge2N^{3/2}/C_1$, so only $\log(4Y)\ll\log N$ occurs in \cref{lem:count}, and the choice $\Lambda=2N/\log N$ absorbs it.
\end{remark}

\subsection{Proof of \texorpdfstring{\cref{thm:depth}}{Theorem 1.4}}
Put $\lambda=\log(2+t)$ and $\phi_s(t)=t^{-s/(s+1)}(1+\lambda)^{1/(s+1)}$, so that $\varrho=\min\{1,\phi_1\}$ in \eqref{eq:tail-one}. The function $\phi_s$ is decreasing on $t>0$: the derivative of $\log\phi_s$ is negative exactly when $s(2+t)(1+\lambda)>t$, which holds. We must show $w(Y,S)\ll_sY\min\{1,\phi_s(t)\}$.

Always $w(Y,S)\le\psi(2Y)<3Y$, by \cite[Theorem~12]{RosserSchoenfeld}. If an admissible \mbox{$p\in(Y,2Y]$} has $h_p\ge S$, then $p^S$ divides $\alpha_1^{p-1}-\beta_1^{p-1}$, which lies in $(0,\alpha_1^{p-1})$, so \mbox{$S\log p<(p-1)\log\alpha_1$}; as $m\ge\log\alpha_1$,
\begin{equation}\label{eq:empty}
w(Y,S)>0\quad\text{implies}\quad t=\frac Sm<\frac{p-1}{\log p}<\frac{2Y}{\log Y}.
\end{equation}
Let $t_0$ and $Y_0$ be large in terms of $s$. If $t\le t_0$, then, as $\phi_s$ is decreasing,
\[
w(Y,S)<3Y\le\frac{3Y\min\{1,\phi_s(t)\}}{\min\{1,\phi_s(t_0)\}}.
\]
If $Y\le Y_0$ and $w(Y,S)>0$, then $t<2Y_0/\log2$ by \eqref{eq:empty}, and the same bound holds with $t_0$ replaced by $2Y_0/\log2$. So we may assume $t>t_0$, $Y>Y_0$ and $t<2Y/\log Y$, and we choose
\[
B=\bigl\lfloor(t\lambda)^{1/(s+1)}\bigr\rfloor,\qquad\text{so that}\qquad(t\lambda)^{s/(s+1)}<d=(B+1)^s\le2^s(t\lambda)^{s/(s+1)}.
\]
For $t_0\ge3^{s+1}$ we have $B\ge3$ and $d\ge4$. For $Y\ge4$, $t<2Y/\log Y$ gives $2+t\le4Y$ and $\lambda\le\log4Y\le2\log Y$, so $t\lambda\le4Y$ and $d\le2^s(4Y)^{s/(s+1)}\le Y/8$ once $Y_0$ is large in terms of $s$. Thus \eqref{eq:d-range} holds, and we bound the two terms of \eqref{eq:main-ineq}. First, $Bm/S=B/t\le(t\lambda)^{1/(s+1)}/t\le\phi_s(t)$. Second, $(1+\log u)/u$ decreases for $u\ge1$, and $\log(t\lambda)\le2\lambda$ because $t<2+t$ and $\log\lambda\le\lambda$; so
\[
\frac{1+\log d}d\le\frac{1+2\lambda}{(t\lambda)^{s/(s+1)}}=t^{-s/(s+1)}\lambda^{1/(s+1)}\cdot\frac{1+2\lambda}\lambda\le4\phi_s(t),
\]
as $\lambda\ge\log2$. Hence $w(Y,S)\ll Y\phi_s(t)$, with an absolute implied constant, which with $w(Y,S)<3Y$ proves \eqref{eq:depth-tail}.

For \eqref{eq:depth-moment}, the admissible $p\in(Y,2Y]$ with $h_p<m$ contribute less than \mbox{$\psi(2Y)<3Y$}. For $\ell\ge0$, those with $2^\ell m\le h_p<2^{\ell+1}m$ have $(h_p/m)^\sigma<2^{(\ell+1)\sigma}$ and \mbox{$h_p\ge S_\ell=\lceil2^\ell m\rceil$}, where $S_\ell/m\ge2^\ell$; as $\phi_s$ is decreasing, \eqref{eq:depth-tail} bounds the sum of $\log p$ over them by $O_s(Y\phi_s(2^\ell))$. Hence
\[
\sum_{Y<p\le2Y}\Bigl(\frac{h_p}m\Bigr)^\sigma\log p\ll_sY\Bigl(1+\sum_{\ell\ge0}2^{(\ell+1)\sigma}\,2^{-\ell s/(s+1)}\bigl(1+\log(2+2^\ell)\bigr)^{1/(s+1)}\Bigr),
\]
and the series converges because $\sigma<s/(s+1)$.

\begin{proof}[Proof of \cref{cor:onebase}]
Take $s=1$ and $r_1=r$, so that $m=\log H(r)=\log\alpha_1$; every odd prime $p\le x$ lies in $(Y,2Y]$ for exactly one $Y=2^i$ with $i\ge1$ and $Y<x$, and if $2$ is admissible then $2^{h_2(r)}$ divides $\alpha_1-\beta_1\in(0,H(r))$, so $h_2(r)\log2<m$. The first bound is trivial for $T<2$, and for $T\ge2$ the prime $2$ is not counted. Put $S=\lceil Tm\rceil$, so that $h_p(r)\ge Tm$ exactly when $h_p(r)\ge S$, and $t\ge T$. As $\varrho$ is nonincreasing and $\varrho(T)^2\le2\log(2+T)/T$ for $T\ge1$, dividing \eqref{eq:depth-tail} by $\log Y$ shows that the primes counted in $(Y,2Y]$ number $O(Y(\log(2+T)/T)^{1/2}/\log Y)$, and summing over $Y$ gives $O(\pi(x)(\log(2+T)/T)^{1/2})$. For the second bound, $\sum_{Y<p\le2Y}h_p(r)\log p=\sum_{S\ge1}w(Y,S)$, in which only $S<2Ym/\log Y$ occur by \eqref{eq:empty}; for these $S$ we have $1+\log(2+t)\ll\log Y$, so \eqref{eq:depth-tail} bounds the sum by $O\bigl(Y(m\log Y)^{1/2}\sum_{S<2Ym/\log Y}S^{-1/2}\bigr)=O(Y^{3/2}m)$. Summing over $Y=2^i<x$ and adding $h_2(r)\log2<m$ gives the bound.
\end{proof}

\section{Lucas and Lehmer numbers}\label{sec:lehmer}

In this section we prove the analogues of \cref{thm:main} and its corollaries for Lucas and Lehmer numbers. The main step is \cref{thm:depth} at $s=1$ for a base of norm $1$ in a quadratic field. The ratio of the two roots of a Lehmer pair is either rational or a quadratic irrationality of norm $1$. For $n>30$ one has $P(\tilde u_n)\ge n-1$, since by a theorem of Bilu, Hanrot and Voutier $\tilde u_n$ then has a primitive divisor (see \cite[p.~293]{Stewart13}). For these numbers Stewart proved \eqref{eq:stewart} for all $n$ beyond a constant depending on the number of distinct prime factors of $\alpha\beta$ and on the discriminant of $\Q(\alpha/\beta)$ \cite[Theorem~1.1]{Stewart13}. The almost-all bound of \cref{tab:bounds} is due to him when $\alpha$ and $\beta$ are real \cite[Theorem~2 and p.~431]{Stewart77}, and to Shorey and Stewart when they are complex \cite[Theorem~2]{ShoreyStewart81}. Bilu, Gun and Hong \cite[Theorem~1.3]{BiluGunHong} treated an element $\gamma$ of norm $\pm1$ of a quadratic field $K$ of discriminant $D_K$ that is not a root of unity. They proved that for every $n\ge\exp\exp(\max\{10^9,3|D_K|\})$ some prime of $K$ dividing $\gamma^n-1$ lies above a rational prime $p\ge n\exp(0.0002\log n/\log\log n)$, and Hong \cite[Theorem~1.2]{Hong22} removed the condition on the norm.

\Cref{sec:main} uses $a$ and $b$ through four facts only: $P(a^n-b^n)\ge P_*(n)$, the disjointness of the sets $\cP_n$, \cref{lem:threshold} and \eqref{eq:tail-one}. Each has an analogue for the ratio $\gamma$ of a Lehmer pair. For the first three these are $P(\tilde u_n)\ge P_*(n)$ and the disjointness of the sets $\cP_n(\gamma)$ defined below, both in \cref{lem:lcyclo}, and \cref{lem:lthreshold}. The analogue of \eqref{eq:tail-one} is \cref{thm:quad} below if $\gamma$ is quadratic and \cref{thm:depth} at $s=1$ if $\gamma$ is rational. So \cref{sec:main} carries over (\cref{sec:lehmer:main}).

\Cref{sec:lehmer:depth} proves \cref{thm:quad} by the determinant of \cref{sec:depth}, and does not depend on \cref{sec:lehmer:cyclo,sec:lehmer:main}. A prime $p$ that splits in $K$ gives $\gamma^{p-1}\equiv1$, and an inert one $\gamma^{p+1}\equiv1$, modulo the primes above $p$ (\cref{lem:qdepth}); so there are two determinants, one for each kind of prime. Their entries lie in $K$, so the product formula in $K$ takes the place of the inequality $\log|\Delta|\ge\sum_pv_p(\Delta)\log p$ for a nonzero integer.

\subsection{Results}\label{sec:lehmer:results}

A \emph{Lehmer pair} is a pair $(\alpha,\beta)$ of complex numbers such that $(\alpha+\beta)^2$ and $\alpha\beta$ are coprime nonzero integers and $\alpha/\beta$ is not a root of unity; we order it so that $|\alpha|\ge|\beta|$. Its Lehmer numbers are $\tilde u_n=(\alpha^n-\beta^n)/(\alpha-\beta)$ for odd $n$ and $\tilde u_n=(\alpha^n-\beta^n)/(\alpha^2-\beta^2)$ for even $n$. A Lehmer pair with $\alpha+\beta\in\Z$ is a \emph{Lucas pair}, and its Lucas numbers are $u_n=(\alpha^n-\beta^n)/(\alpha-\beta)$; the Fibonacci numbers $F_n$ are those of the pair $\bigl((1+\sqrt5)/2,(1-\sqrt5)/2\bigr)$. All of these are nonzero integers, and for a nonzero integer $k$ we put $P(k)=P(|k|)$. The ratio $\gamma=\alpha/\beta$ of a Lehmer pair is either a rational number other than $0$ and $\pm1$, or an element of norm $1$ of the quadratic field $\Q(\gamma)$ that is not a root of unity, and $h(\gamma)=\log|\alpha|$ for the absolute logarithmic Weil height $h$ (\cref{sec:lehmer:cyclo}).

For $\gamma$ of either kind let $K=\Q(\gamma)$, which is $\Q$ if $\gamma$ is rational, with ring of integers $\cO_K$. For $n\ge1$ let $\cP_n(\gamma)$ be the set of rational primes $p$ such that $\gamma$ is a unit at some prime $\fp$ of $K$ above $p$ and has order $n$ in $(\cO_K/\fp)^\times$, and let $P_*(n)$ be the largest element of $\cP_n(\gamma)$, or $1$ if it is empty. For $\gamma=a/b$ these are the set $\cP_n$ and the number $P_*(n)$ of \cref{sec:cyclo,sec:main}.

\needspace{4\baselineskip}
\begin{theorem}\label{thm:lehmer}
There is an effectively computable absolute constant $C'$ such that for every $\gamma$ that is either a rational number other than $0$ and $\pm1$ or an element of norm $1$ of a quadratic field that is not a root of unity, all $0<\varepsilon<1/2$ and all $x\ge3$,
\begin{align*}
\#\{n\le x:\ P_*(n)<n^{3/2-\varepsilon}\}&\le C'x^{1-\varepsilon}\log\log x,\\
\#\{q\le x\text{ prime}:\ P_*(q)<q^{3/2-\varepsilon}\}&\le C'x^{1-\varepsilon}.
\end{align*}
Consequently, for every Lehmer pair $(\alpha,\beta)$ both bounds hold with $P(\tilde u_n)$ and $P(\tilde u_q)$ in place of $P_*(n)$ and $P_*(q)$. If $(\alpha,\beta)$ is a Lucas pair, they hold with $P(u_n)$ and $P(u_q)$, and the first holds with $P(\alpha^n+\beta^n)$.
\end{theorem}

For $\gamma$ of degree $2$ and norm $1$, \cref{thm:lehmer} gives the conclusion of \cite[Theorem~1.3]{BiluGunHong} for almost all $n$, with $n^{3/2-\varepsilon}$ in place of $n\exp(0.0002\log n/\log\log n)$. Indeed, each $p\in\cP_n(\gamma)$ lies below a prime of $K$ dividing $\gamma^n-1$, so by the first bound of \cref{thm:lehmer} the exceptions $n\le x$ number at most $C'x^{1-\varepsilon}\log\log x$.

Let $K$ be a quadratic field of discriminant $D_K$, with ring of integers $\cO_K$, and let $\gamma\in K$ be an element of norm $1$ that is not a root of unity. We call a prime $p$ \emph{admissible} if $p\nmid D_K$ and $\gamma$ is a unit at every prime of $K$ above $p$. For $p\nmid D_K$ we write $(D_K/p)=1$ if $p$ splits in $K$ and $(D_K/p)=-1$ if $p$ is inert.

\begin{lemma}\label{lem:qdepth}
Let $p$ be an admissible prime and $\fp$ a prime of $K$ above $p$. Then $\gamma^{p-(D_K/p)}\equiv1\pmod\fp$, and $v_\fp(\gamma^{p-(D_K/p)}-1)$ is the same at every prime $\fp$ above $p$.
\end{lemma}

\begin{proof}
Write $\bar x$ for the conjugate of $x\in K$; then $\bar\gamma=\gamma^{-1}$. If $p$ splits, then $\cO_K/\fp=\mathbb F_p$, so $\gamma^{p-1}\equiv1\pmod\fp$, and the other prime above $p$ is $\bar\fp$, at which the valuation of $\gamma^{p-1}-1$ is \mbox{$v_\fp(\gamma^{1-p}-1)=v_\fp(\gamma^{p-1}-1)$}, as $\gamma$ is a unit at $\fp$. If $p$ is inert, then $\fp=p\cO_K$, and conjugation induces the automorphism $x\mapsto x^p$ of $\cO_K/\fp=\mathbb F_{p^2}$, so $\gamma^p\equiv\gamma^{-1}\pmod\fp$.
\end{proof}

We call this valuation the \emph{depth} $h_p(\gamma)\ge1$ of $p$ at base $\gamma$. For a rational base, with $p-1$ in place of $p-(D_K/p)$, it is the depth of \cref{sec:intro}. For rational $r\ne0,\pm1$ we have $h(r)=\log H(r)\ge\log2$. If $a_0X^2-a_1X+a_0$ is the minimal polynomial of $\gamma$ over $\Z$, then $2h(\gamma)=\log a_0+|\log|\gamma||$, and
\begin{equation}\label{eq:hlow}
h(\gamma)\ge\tfrac12\log2.
\end{equation}
Indeed, if $a_0=1$, then $\gamma$ is an algebraic integer, $K$ is real by Kronecker's theorem, as $|\gamma|^2=\gamma\bar\gamma=1$ if $K$ is imaginary, and $|a_1|=|\gamma+\gamma^{-1}|\ge3$ gives $\max\{|\gamma|,|\gamma|^{-1}\}>2$.

\begin{theorem}\label{thm:quad}
Let $K$ be a quadratic field, let $\gamma\in K$ be an element of norm $1$ that is not a root of unity, and put $m=h(\gamma)$. For integers $Y\ge2$ and $S\ge1$ put $t=S/m$. Then, with both sums over admissible primes,
\begin{equation}\label{eq:qtail}
\sum_{\substack{Y<p\le2Y\\ h_p(\gamma)\ge S}}\log p\ll Y\min\Bigl\{1,\ \Bigl(\frac{1+\log(2+t)}t\Bigr)^{1/2}\Bigr\},
\end{equation}
and for $0<\sigma<1/2$,
\[
\sum_{Y<p\le2Y}\Bigl(\frac{h_p(\gamma)}m\Bigr)^{\sigma}\log p\ll_\sigma Y.
\]
The implied constants are effective; the first is absolute and the second depends only on $\sigma$.
\end{theorem}

This is \cref{thm:depth} at $s=1$ for these bases, with $h(\gamma)$ in place of $m=\log H(r_1)$, and as there the constant in \eqref{eq:qtail} is absolute. For a single prime, the bounds of Stewart \cite[Lemma~4.3]{Stewart13} and of Bilu, Gun and Hong \cite[Theorem~1.5]{BiluGunHong} for $v_\fp(\gamma^n-1)$, at $n=p-(D_K/p)$, give $h_p(\gamma)\le p^{1-o(1)}$ for fixed $\gamma$.

\begin{corollary}\label{cor:lehmer}
Let $(\alpha,\beta)$ be a Lehmer pair. In \ref{cor:lehmer:a} and \ref{cor:lehmer:b}, $\tilde u_n$ may be replaced by $u_n$ if $(\alpha,\beta)$ is a Lucas pair.
\begin{enumerate}
\item\label{cor:lehmer:a} Let $f$ be a positive function on the positive integers with $f(n)\to\infty$. Then $P(\tilde u_n)\ge n^{3/2}/f(n)$ for all $n$ outside a set of asymptotic density zero, and $P(\tilde u_q)\ge q^{3/2}/(f(q)\log q)$ for all primes $q$ outside a set of relative density zero among the primes.
\item\label{cor:lehmer:b} For every real $c<1/2$ the series $\sum_{n\ge1}n^c/P(\tilde u_n)$ converges.
\item\label{cor:lehmer:c} \Cref{cor:onebase} holds for every $\gamma$ as in \cref{thm:quad}, uniformly in $\gamma$, with $h(\gamma)$ in place of $\log H(r)$ and $p$ over the admissible primes. In particular, uniformly in real $T\ge1$ and $x\ge2$, with $p$ over the primes other than $5$,
\begin{gather*}
\#\{p\le x:\ v_p(F_{p-(p/5)})\ge T\}\ll\pi(x)\Bigl(\frac{\log(2+T)}T\Bigr)^{1/2},\\
\sum_{p\le x}v_p(F_{p-(p/5)})\log p\ll x^{3/2}.
\end{gather*}
\end{enumerate}
\end{corollary}

\subsection{Cyclotomic values at a Lehmer pair}\label{sec:lehmer:cyclo}

In this subsection $(\alpha,\beta)$ is a Lehmer pair, $R=(\alpha+\beta)^2$, $Q=\alpha\beta$, $\gamma=\alpha/\beta$ and $K=\Q(\gamma)$. If $\gamma$ is rational, we put $(D_K/p)=1$ for every $p$ and call $p$ admissible if it divides neither the numerator nor the denominator of $\gamma$; then $h_p(\gamma)$ is the depth of \cref{sec:intro}. The congruence \eqref{eq:unit-quotient} holds, with the same proof, modulo a prime $\fp$ of $K$ above $p$, for units $u\ne w$ at $\fp$ with $u\equiv w\pmod\fp$ and $p\nmid k$.

\needspace{4\baselineskip}
\begin{lemma}\label{lem:lcyclo}
\begin{enumerate}
\item\label{lem:lcyclo:a} The primitive polynomial \mbox{$QX^2-(R-2Q)X+Q$} has the roots $\gamma$ and $\gamma^{-1}$, so $\gamma$ is rational or has norm $1$ in $K$. It is real or of absolute value $1$, $h(\gamma)=\log|\alpha|\ge\frac12\log2$, and $\gamma$ is a unit at a prime $\fp$ of $K$ if and only if $\fp\nmid Q$.
\item\label{lem:lcyclo:b} The sets $\cP_n(\gamma)$ are pairwise disjoint. If $n\ge3$ and $p\in\cP_n(\gamma)$, then $p$ is admissible, $n$ divides $p-(D_K/p)$, so that $p\ge n-1$, and $h_p(\gamma)$ equals $v_p(\Phi_n(\alpha,\beta))$ and $v_\fp(\gamma^n-1)$ for every prime $\fp$ of $K$ above $p$.
\item\label{lem:lcyclo:c} For $n\ge3$, $\Phi_n(\alpha,\beta)$ is an integer congruent to $R^{\varphi(n)/2}$ modulo $Q$, and it divides $\tilde u_n$, and $u_n$ if $(\alpha,\beta)$ is a Lucas pair. For a Lucas pair and $n\ge2$, $\Phi_{2n}(\alpha,\beta)$ divides $\alpha^n+\beta^n$.
\item\label{lem:lcyclo:d} For $n\ge3$, $\log|\Phi_n(\alpha,\beta)|\ge\varphi(n)\log|\alpha|-2^{\omega(n)-1}(\kappa_n+\log2)$, where \mbox{$\kappa_n=2\log|\alpha|+\log2$} if $\gamma$ is real and \mbox{$\kappa_n=16\cdot10^{12}(\log|\alpha|+1)\log(n+1)$} if $|\gamma|=1$.
\end{enumerate}
Consequently \mbox{$P(\tilde u_n)\ge P_*(n)$} for $n\ge3$, and for a Lucas pair also \mbox{$P(u_n)\ge P_*(n)$} and \mbox{$P(\alpha^n+\beta^n)\ge P_*(2n)$}. For $n\ge8$, moreover, $|\Phi_n(\alpha,\beta)|=N_n\prod_{p\in\cP_n(\gamma)}p^{h_p(\gamma)}$ with $N_n\mid n$, and
\begin{equation}\label{eq:lweight}
\sum_{p\in\cP_n(\gamma)}h_p(\gamma)\log p\ge\varphi(n)\log|\alpha|-2^{\omega(n)-1}(\kappa_n+\log2)-\log n.
\end{equation}
\end{lemma}

That $\Phi_n(\alpha,\beta)$ is an integer prime to $\alpha\beta$ for $n\ge3$, and that its primitive prime factors are congruent to $\pm1$ modulo $n$, are classical (see \cite[p.~292]{Stewart13} and \cite[Lemmas~1 and~6]{Stewart77}). The factorization rests on Schinzel's bound for the non-primitive part, as proved in \cite[Lemma~4.5]{BiluLuca21}, which needs $n\ge8$ when $\gamma$ is quadratic: for the Fibonacci pair, $\Phi_6(\alpha,\beta)=4$.

\begin{proof}
\ref{lem:lcyclo:a} As $\gamma+\gamma^{-1}=(\alpha^2+\beta^2)/(\alpha\beta)=(R-2Q)/Q$, $\gamma$ is a root of \mbox{$f=QX^2-(R-2Q)X+Q$}, which is primitive as $\gcd(Q,R)=1$, and whose other root is $\gamma^{-1}$. As $|\gamma|\ge1$, $f$ has Mahler measure $|Q||\gamma|=|\alpha|^2$, so $h(\gamma)=\log|\alpha|$, also when $f$ is reducible, as $h(\gamma^{-1})=h(\gamma)$; and $h(\gamma)\ge\frac12\log2$ by \eqref{eq:hlow}. The numbers $\alpha^2=Q\gamma$ and $\beta^2=Q\gamma^{-1}$ of $K$ are the roots of $X^2-(R-2Q)X+Q^2$, so they are algebraic integers, real if its discriminant $R(R-4Q)$ is positive and complex conjugates, with $|\gamma|=1$, if it is negative. No prime of $K$ divides both, as it would divide $\alpha^2+\beta^2+2Q=R$ and $Q$; since $\alpha^2\beta^2=Q^2$, $\gamma=\alpha^2/Q$ is a unit at $\fp$ if $\fp\nmid Q$, and $v_\fp(\gamma)=\pm v_\fp(Q)$ otherwise.

\ref{lem:lcyclo:b} If $K\ne\Q$, then $\gamma$ is a unit at a prime $\fp$ if and only if it is one at the conjugate prime $\bar\fp$, and its orders modulo $\fp$ and $\bar\fp$ agree, as $\bar\gamma=\gamma^{-1}$; so $p$ lies in at most one set $\cP_n(\gamma)$. Let $n\ge3$, $p\in\cP_n(\gamma)$ and $\fp\mid p$; then $\gamma$ has order $n$ modulo $\fp$, and $p\nmid Q$ by \ref{lem:lcyclo:a}. If $p$ ramified in $K$, conjugation would induce the identity on $\cO_K/\fp=\mathbb F_p$, and $\gamma\equiv\gamma^{-1}\pmod\fp$ would contradict $n\ge3$. So $p$ is admissible, and $n$ divides $p-(D_K/p)$ by \cref{lem:qdepth}, or by Fermat's little theorem if $K=\Q$. As $\fp$ divides no $\gamma^e-1$ with $e\mid n$, $e<n$, we have $v_\fp(\gamma^n-1)=v_\fp(\Phi_n(\gamma))$, and \eqref{eq:unit-quotient} with $u=\gamma^n$, $w=1$ and $k=(p-(D_K/p))/n<p$ gives $v_\fp(\gamma^n-1)=h_p(\gamma)$. Finally $\Phi_n(\alpha,\beta)=(\beta^2)^{\varphi(n)/2}\Phi_n(\gamma)$, where $\beta^2$ is a unit at $\fp$, $\Phi_n(\alpha,\beta)$ is an integer by \ref{lem:lcyclo:c}, and $p$ is unramified.

\ref{lem:lcyclo:c} For $n\ge3$ the form $\Phi_n(x,y)$ is symmetric, as $\Phi_n$ is self-reciprocal, and homogeneous of even degree $\varphi(n)$, so it is a polynomial with integer coefficients in $(x+y)^2$ and $xy$, whose coefficient at $(x+y)^{\varphi(n)}$ is $\Phi_n(1,0)=1$. Hence $\Phi_n(\alpha,\beta)$ is an integer congruent to $R^{\varphi(n)/2}$ modulo $Q$. From $x^n-y^n=\prod_{e\mid n}\Phi_e(x,y)$ and $\Phi_1(\alpha,\beta)\Phi_2(\alpha,\beta)=\alpha^2-\beta^2$ we get $\tilde u_n=\prod_{e\mid n,\,e\ge3}\Phi_e(\alpha,\beta)$, and $u_n$ is $\tilde u_n$ or $(\alpha+\beta)\tilde u_n$. Likewise $\alpha^n+\beta^n$ is the product of the $\Phi_e(\alpha,\beta)$ over the $e\mid2n$ with $e\nmid n$, which are even; for a Lucas pair all these factors are integers, $\Phi_2(\alpha,\beta)=\alpha+\beta$ included.

\ref{lem:lcyclo:d} As $\Phi_n(x,y)=x^{\varphi(n)}\Phi_n(y/x)$, $\Phi_n(z)=\prod_{e\mid n}(z^e-1)^{\mu(n/e)}$ and $\sum_{e\mid n}\mu(n/e)=0$, we have $|\Phi_n(\alpha,\beta)|=|\alpha|^{\varphi(n)}\prod_{e\mid n}|1-\gamma^{-e}|^{\mu(n/e)}$. Each factor is at most $2$, as $|\gamma|\ge1$, and at least $\exp(-\kappa_n)$. If $\gamma$ is real, then $|\gamma|>1$, and as $\alpha^2$ and $\beta^2$ are real of the same sign, $|\alpha|^2-|\beta|^2=(R(R-4Q))^{1/2}\ge1$, so $|1-\gamma^{-e}|$ is at least $1-|\beta/\alpha|$, which is at least \mbox{$(|\alpha|^2-|\beta|^2)/(2|\alpha|^2)\ge1/(2|\alpha|^2)$}. If $|\gamma|=1$, then $|1-\gamma^{-e}|=|\gamma^e-1|$, and Bilu and Luca's bound for $\gamma$ of degree $2$ that is not a root of unity \cite[Proposition~3.4]{BiluLuca21} gives \mbox{$|\gamma^e-1|\ge\exp(-10^{12}\cdot2^4(h(\gamma)+1)\log(e+1))$}. Of the divisors $e$ of $n$, $2^{\omega(n)-1}$ have $\mu(n/e)=1$.

By \ref{lem:lcyclo:b} every $p\in\cP_n(\gamma)$ divides $\Phi_n(\alpha,\beta)$, which gives the consequences by \ref{lem:lcyclo:c}. Let $n\ge8$, let $p\notin\cP_n(\gamma)$ divide $\Phi_n(\alpha,\beta)$, and let $\fp$ be a prime of $K$ above $p$, of ramification index $e_\fp$. Then $p\nmid Q$ by \ref{lem:lcyclo:c}, so $\gamma$ and $\beta^2$ are units at $\fp$, and $\fp$ is not a primitive divisor of $\gamma^n-1$ in Bilu and Luca's sense. As $n\ge2^{[K:\Q]+1}$, \cite[Lemma~4.5]{BiluLuca21} gives $v_\fp(\Phi_n(\gamma))\le v_\fp(n)$, so $v_p(\Phi_n(\alpha,\beta))=v_\fp(\Phi_n(\gamma))/e_\fp\le v_p(n)$. With \ref{lem:lcyclo:b} this gives the factorization, and \eqref{eq:lweight} follows from \ref{lem:lcyclo:d} and $N_n\le n$.
\end{proof}

\needspace{4\baselineskip}
\begin{lemma}\label{lem:lthreshold}
There is an effectively computable absolute constant $n_1\ge16$ such that for every Lehmer pair $(\alpha,\beta)$, with $\gamma=\alpha/\beta$, and all $n\ge n_1$,
\begin{equation}\label{eq:lhalf}
\sum_{p\in\cP_n(\gamma)}h_p(\gamma)\log p\ge\frac12\varphi(n)\log|\alpha|.
\end{equation}
In particular $\cP_n(\gamma)$ is not empty. Every $p\in\cP_n(\gamma)$, for any $n\ge3$, satisfies $p\ge n-1$ and $h_p(\gamma)\log p\le n\log|\alpha|+\log2$.
\end{lemma}

Bilu, Gun and Hong prove \eqref{eq:lhalf} with $0.9$ in place of $\frac12$, for $n\ge\exp(10^6)$ when $\gamma$ is rational and for $n\ge\exp\exp(\max\{10^9,3|D_K|\})$ when it is quadratic, in the proofs of their Theorems~1.2 and~1.3 \cite[(9.5) and (10.7)]{BiluGunHong}.

\begin{proof}
Let $n\ge8$, and recall $\log|\alpha|\ge\frac12\log2>\frac13$. If $\gamma$ is real, the right side of \eqref{eq:lweight} is $(\varphi(n)-2^{\omega(n)})\log|\alpha|-2^{\omega(n)}\log2-\log n$, and as $\log2\le2\log|\alpha|$ and $\log n\le3\log|\alpha|\log n$, it is at least $\frac12\varphi(n)\log|\alpha|$ as soon as $\varphi(n)\ge6\cdot2^{\omega(n)}+6\log n$; no lower bound for linear forms in logarithms enters. If $|\gamma|=1$, then $\log|\alpha|+1\le4\log|\alpha|$, $2^{\omega(n)-1}\log2\le2^{\omega(n)}\log|\alpha|$ and $\log n\le3\log|\alpha|\log(n+1)$ bound the right side of \eqref{eq:lweight} below by $(\varphi(n)-3.3\cdot10^{13}\cdot2^{\omega(n)}\log(n+1))\log|\alpha|$. Since $2^{\omega(n)}\le64n^{1/4}$ and $\varphi(n)\ge\sqrt{n/2}$ (see the proof of \cref{lem:threshold}), both are at least $\frac12\varphi(n)\log|\alpha|$ for all $n$ beyond an effectively computable absolute constant $n_1$; when $|\gamma|=1$ these bounds make $n_1$ of order $10^{72}$. For $n\ge3$, $p\ge n-1$ by \cref{lem:lcyclo}\ref{lem:lcyclo:b}, and $(\alpha^n-\beta^n)^2=(\beta^2)^n(\gamma^n-1)^2$ is a nonzero integer, $(R-4Q)\tilde u_n^2$ or $R(R-4Q)\tilde u_n^2$, of absolute value at most $4|\alpha|^{2n}$ and divisible exactly by $p^{2h_p(\gamma)}$.
\end{proof}

\subsection{Proof of \texorpdfstring{\cref{thm:lehmer}}{Theorem 6.1}}\label{sec:lehmer:main}

Replacing $\gamma$ by $\gamma^{-1}$ changes neither the sets $\cP_n(\gamma)$, nor the depths, nor $h(\gamma)$, so we may assume $|\gamma|\ge1$, and then $\gamma$ is the ratio of a Lehmer pair: of $(c,e)$ if $\gamma=c/e$ in lowest terms, and of the roots of $X^2-(a_1+2a_0)^{1/2}X+a_0$ if $a_0X^2-a_1X+a_0$ is the minimal polynomial of a quadratic $\gamma$, as $a_1+2a_0\ne0$ and $a_0$ are coprime. So let $(\alpha,\beta)$ be a Lehmer pair, $\gamma=\alpha/\beta$ and $m=h(\gamma)=\log|\alpha|$, and let $n_1$ now be the constant of \cref{lem:lthreshold}.

We follow \cref{sec:main} with $m$ in place of $\log a$. The bound \eqref{eq:tail-one} holds with the sum over the admissible primes: for quadratic $\gamma$ it is \eqref{eq:qtail}, and for rational $\gamma$ it is \cref{thm:depth} at $s=1$ and $r_1=|\gamma|$, as $h_p(\gamma)=h_p(|\gamma|)$ at the primes of $(Y,2Y]$, which are odd. \Cref{lem:count} holds for $\gamma$, with $\Theta_y(u)$ over admissible primes, by its proof with the following changes. The sets $\cP_n(\gamma)$ are disjoint (\cref{lem:lcyclo}). For $n\in(N,2N]$ and $p\in\cP_n(\gamma)$, \cref{lem:lthreshold} gives $p\ge n-1>N-1\ge15$, so that the left side of \eqref{eq:count} is empty for $y\le N-1$, and $h_p(\gamma)\log p\le nm+\log2\le(2N+2)m$, as $\log2\le2m$, so that $z_p\le(2N+2)/\log(N-1)<4N/\log N$; we take $\Lambda=4N/\log N$, and then $\Lambda\log N=4N$.

The proof of \cref{thm:main} now gives both bounds of \cref{thm:lehmer} for $P_*(n)$ and $P_*(q)$. There we count the $n$ in the intervals $(N,2N]$ with $N\ge n_1$, and count every integer that the dyadic intervals omit as an exception; there are fewer than $2n_1$ of these, and every $n<n_1$ is among them. As $P(\tilde u_n)\ge P_*(n)$ and $P(u_n)\ge P_*(n)$ for $n\ge3$ (\cref{lem:lcyclo}), and the $n\le2$, where $\tilde u_n=1$, are among these exceptions, the same bounds hold for $P(\tilde u_n)$ and $P(u_n)$. For a Lucas pair, the $n\le x$ with \mbox{$P(\alpha^n+\beta^n)<n^{3/2-\varepsilon}$}, other than $n=1$, have $P_*(2n)<(2n)^{3/2-\varepsilon}$ with $2n\le2x$. By the first bound at $2x$ they number at most \mbox{$1+C'(2x)^{1-\varepsilon}\log\log2x\ll(1+C')x^{1-\varepsilon}\log\log x$}, with an absolute implied constant as $x\ge3$, and we enlarge $C'$ accordingly.

\begin{proof}[Proof of \cref{cor:lehmer}\ref{cor:lehmer:a} and \ref{cor:lehmer:b}]
The proofs of \cref{cor:density,cor:series} use $a$ and $b$ only through $P(a^n-b^n)\ge P_*(n)$ for $n\ge n_1$, \cref{lem:count} and $A_N(y)=0$ for $y\le N$. With $A_N(y)=0$ for $y\le N-1$ and the integral over $[N-1,N^2]$, they give \ref{cor:lehmer:a} and \ref{cor:lehmer:b} for $P(\tilde u_n)$, $P(u_n)$ and $P_*(n)$.
\end{proof}

\subsection{Proof of \texorpdfstring{\cref{thm:quad}}{Theorem 6.3}}\label{sec:lehmer:depth}

Let $K$, $\gamma$ and $m=h(\gamma)$ be as in \cref{thm:quad}, let $N\fp$ be the norm of a prime $\fp$ of $K$, and let $\tau$ run over the two embeddings of $K$ into $\mathbb C$. For $\xi\in K^\times$ we use the product formula $\sum_\fp v_\fp(\xi)\log N\fp=\sum_\tau\log|\tau\xi|$ and the height in the form
\begin{equation}\label{eq:product}
2h(\xi)=\sum_\tau\log^+|\tau\xi|+\sum_\fp\max\{0,-v_\fp(\xi)\}\log N\fp,
\end{equation}
the sums over the primes of $K$.
For $\chi=\pm1$ let $w_\chi(Y,S)$ be the part of the left side $w(Y,S)$ of \eqref{eq:qtail} that comes from the primes with $(D_K/p)=\chi$.

Let $B\ge1$ be an integer and $d=B+1$, assume \eqref{eq:d-range}, and let $A$, $W=d(A+1)$, $k$, $L$, the $F_i$, the sources and the targets be as in \cref{sec:depth:integer} at $s=1$, so that \eqref{eq:sizes} holds (with $A+1$ for the $K$ of \cref{sec:depth}). For $\chi=1$ put $x^*=x+1$ at a source and $x^*=x$ at a target, as there, and for $\chi=-1$ put $x^*=x$ at a source and $x^*=x+1$ at a target. Then $|x^*|\le2Y$, and $x^*=(x-p)^*+p-\chi$ if $x$ is a target and $x-p$ a source. Let $M_\chi$ be the matrix with the rows $(x,j)$ of \cref{sec:depth:integer}, the $W$ columns $(b,i)$ with $0\le b\le B$ and $0\le i\le A$, and entries $\gamma^{bx^*}[U^j]F_i(x+LU)\in K$. The proof of \cref{lem:rank}, with $g=\gamma^b$, shows that $M_\chi$ has rank $W$, as it uses only that these $d$ numbers are distinct and that $(x+e)^*=x^*+e$ when $x$ and $x+e$ are both sources or both targets. Let $\Delta_\chi\in K$ be a nonzero $W\times W$ minor of $M_\chi$.

Let $p\in(Y,2Y]$ be an admissible prime with $(D_K/p)=\chi$ and $h_p(\gamma)\ge S$, and $\fp$ a prime of $K$ above $p$. The completion $\cO_\fp$ of $\cO_K$ at $\fp$ is $\Zp$, or the ring of integers of the unramified quadratic extension of $\Qp$; its maximal ideal is $p\cO_\fp$, the entries of $M_\chi$ lie in $\cO_\fp$ as $\gamma$ is a unit at $\fp$, and $g=\gamma^b$ satisfies $g^{p-\chi}=1+p^S\eta_g$ with $\eta_g\in\cO_\fp$. So the proof of \cref{lem:local}, over $\cO_\fp$, with $x^*=(x-p)^*+p-\chi$ in place of $x^*=(x-p)^*+p-1$ and with $u_x=1$, gives $v_\fp(\Delta_\chi)\ge YS^2/4$. Let $\mathcal D$ be the set of primes of $K$ above these $p$. As $\sum_{\fp\mid p}\log N\fp=2\log p$, the product formula gives
\[
\frac{YS^2}2\,w_\chi(Y,S)\le\sum_{\fp\in\mathcal D}v_\fp(\Delta_\chi)\log N\fp\le\sum_\tau\log|\tau\Delta_\chi|+\sum_{\fp\notin\mathcal D}\max\{0,-v_\fp(\Delta_\chi)\}\log N\fp.
\]
Put $\vartheta_x=\gamma$ if $x^*\ge0$ and $\vartheta_x=\gamma^{-1}$ if $x^*<0$, and let $J_{x,j}$ be the largest of $1$ and the $|[U^j]F_i(x+LU)|$ with $i\le A$; the entries of the row $(x,j)$ are the $\vartheta_x^{b|x^*|}$, $0\le b\le B$, times integers of absolute value at most $J_{x,j}$. Hadamard's inequality at each $\tau$ gives
\[
\log|\tau\Delta_\chi|\le\sum_{(x,j)}\Bigl(\frac12\log W+B|x^*|\log^+|\tau\vartheta_x|+\log J_{x,j}\Bigr),
\]
and the expansion of $\Delta_\chi$ into products of one entry from each row at each $\fp$ gives
\[
\max\{0,-v_\fp(\Delta_\chi)\}\le\sum_{(x,j)}B|x^*|\max\{0,-v_\fp(\vartheta_x)\},
\]
the sums over the $W$ rows of $\Delta_\chi$. By \eqref{eq:product} and $h(\vartheta_x)=m$,
\[
\frac{YS^2}2\,w_\chi(Y,S)\le W\log W+2\sum_{(x,j)}\bigl(B|x^*|m+\log J_{x,j}\bigr).
\]
As $|x^*|\le2Y$, and $\log J_{x,j}\le(33SY/(8d))(2.04+\log d)$ by the proof of \cref{lem:rank}, this is twice the inequality between the two bounds for $\log|\Delta|$ in the proof of \cref{prop:main} at $s=1$. So \eqref{eq:main-ineq} holds for each $w_\chi$, and, with an absolute implied constant,
\begin{equation}\label{eq:qmain}
\frac{w(Y,S)}Y\ll\frac{Bm}S+\frac{1+\log d}d\qquad\text{if }4\le d=B+1\le\frac Y8.
\end{equation}

If an admissible $p\in(Y,2Y]$ has $h_p(\gamma)\ge S$, then for $\xi=\gamma^{p-(D_K/p)}-1$ the primes above $p$ contribute $2h_p(\gamma)\log p$ to $\sum_\fp\max\{0,v_\fp(\xi)\}\log N\fp$, which is at most $2h(\xi^{-1})=2h(\xi)\le2(p+1)m+2\log2$ by \eqref{eq:product}. As $\log2\le2m$ by \eqref{eq:hlow}, \mbox{$S\log p\le(p+3)m$}, and
\begin{equation}\label{eq:qempty}
w(Y,S)>0\quad\text{implies}\quad t<\frac{2Y+3}{\log Y}.
\end{equation}
The proof of \eqref{eq:depth-tail} at $s=1$ in \cref{sec:depth} now gives \eqref{eq:qtail}, with \eqref{eq:qempty} and \eqref{eq:qmain} in place of \eqref{eq:empty} and \eqref{eq:main-ineq}, and with absolute $t_0$ and $Y_0$. Indeed, for $Y>Y_0$, \mbox{$t<(2Y+3)/\log Y\le3Y/\log Y$} gives $2+t\le4Y$ and $t\lambda\le6Y$, so \mbox{$d\le2(6Y)^{1/2}\le Y/8$} once $Y_0$ is large; and if $Y\le Y_0$ and $w(Y,S)>0$, then $t<(2Y_0+3)/\log2$ by \eqref{eq:qempty}. The moment bound follows from \eqref{eq:qtail} as \eqref{eq:depth-moment} follows from \eqref{eq:depth-tail}.

\begin{proof}[Proof of \cref{cor:lehmer}\ref{cor:lehmer:c}]
The proof of \cref{cor:onebase} applies with $m$ in place of $\log H(r)$, and \eqref{eq:qtail} and \eqref{eq:qempty} in place of \eqref{eq:depth-tail} and \eqref{eq:empty}, so that only \mbox{$S<(2Y+3)m/\log Y$} occur. If $2$ is admissible, then \mbox{$h_2(\gamma)\log2\le3m+\log2\le5m$} by the proof of \eqref{eq:qempty}, so $h_2(\gamma)<8m$, and the first bound is trivial for $T<8$. For the Fibonacci numbers, $\alpha=(1+\sqrt5)/2$ and $\beta=(1-\sqrt5)/2$ give $\gamma=-\alpha^2$, of norm $1$ in $K=\Q(\sqrt5)$, with $D_K=5$ and $h(\gamma)=\log\alpha$ by \cref{lem:lcyclo}\ref{lem:lcyclo:a}. As $\alpha\beta=-1$, every prime $p\ne5$ is admissible, and $(D_K/p)=(p/5)$, by quadratic reciprocity for odd $p$ and as $2$ is inert in $K$. Since $F_n=\beta^n(\gamma^n-1)/\sqrt5$, with $\beta$ and $\sqrt5$ units above $p$, $h_p(\gamma)=v_p(F_{p-(p/5)})$, which is at least $2$ exactly when $p$ is a Wall--Sun--Sun prime. The two bounds follow from the general ones at $T/\log\alpha>T$, as $\log(2+u)/u$ decreases.
\end{proof}

\section*{Declarations}\phantomsection\label{sec:declarations}

\subsection*{Use of AI}
This paper and its results were produced by an AI research system that the author designed, built and directs, running on Anthropic's Claude Fable~5.2 in Claude Code and OpenAI's GPT-6.2 Astra in Codex. The author chooses the problems and prioritizes the work. Separate AI agents checked each result. The system also searched the literature and checked the citations against reliable sources. The author read the paper and takes full responsibility for all of the paper's contents.

\bibliographystyle{amsplain}
\bibliography{refs}

\providecommand{\bysame}{\leavevmode\hbox to3em{\hrulefill}\thinspace}
\providecommand{\MR}{\relax\ifhmode\unskip\space\fi MR }
\providecommand{\MRhref}[2]{%
  \href{http://www.ams.org/mathscinet-getitem?mr=#1}{#2}
}
\providecommand{\href}[2]{#2}
\begin{thebibliography}{10}

\bibitem{Bachmann}
Henrik Bachmann, \emph{There are infinitely many non-{W}olstenholme and non-{W}ieferich primes}, Note dated November 27, 2026, \url{https://www.henrikbachmann.com/uploads/7/7/6/3/77634444/nonwolstenholmeprimes.pdf}; Lean formalization at \url{https://github.com/henrik3141/NonWolstenholmeWieferichLean}.

\bibitem{Banerjee}
Pradipto Banerjee, \emph{Prime divisors of $a^n-b^n$}, Integers \textbf{23} (2023), Paper No. A36, 12 pp., \DOI{10.5281/zenodo.7997984}.

\bibitem{BiluGunHong}
Yuri Bilu, Sanoli Gun, and Haojie Hong, \emph{Uniform explicit {S}tewart theorem on prime factors of linear recurrences}, Acta Arith. \textbf{206} (2022), no.~3, 223--243, \DOI{10.4064/aa211116-13-11}, \arXiv{2108.09857v5}.

\bibitem{BiluLuca21}
Yuri Bilu and Florian Luca, \emph{Binary polynomial power sums vanishing at roots of unity}, Acta Arith. \textbf{198} (2021), no.~2, 195--217, \DOI{10.4064/aa200511-12-9}, \arXiv{2005.05500v2}.

\bibitem{BFKS}
Jean Bourgain, Kevin Ford, Sergei~V. Konyagin, and Igor~E. Shparlinski, \emph{On the divisibility of {F}ermat quotients}, Michigan Math. J. \textbf{59} (2010), no.~2, 313--328, \DOI{10.1307/mmj/1281531459}.

\bibitem{BugeaudLaurent}
Yann Bugeaud and Michel Laurent, \emph{Minoration effective de la distance {$p$}-adique entre puissances de nombres alg{\'e}briques}, J. Number Theory \textbf{61} (1996), no.~2, 311--342, \DOI{10.1006/jnth.1996.0152}.

\bibitem{ErdosShorey}
Paul Erd{\H{o}}s and Tarlok~N. Shorey, \emph{On the greatest prime factor of $2^p-1$ for a prime $p$ and other expressions}, Acta Arith. \textbf{30} (1976), no.~3, 257--265, \DOI{10.4064/aa-30-3-257-265}.

\bibitem{FLS}
Kevin Ford, Florian Luca, and Igor~E. Shparlinski, \emph{On the largest prime factor of the {M}ersenne numbers}, Bull. Aust. Math. Soc. \textbf{79} (2009), no.~3, 455--463, \DOI{10.1017/S0004972709000033}.

\bibitem{Hong22}
Haojie Hong, \emph{Stewart's theorem revisited: suppressing the norm {$\pm1$} hypothesis}, Bol. Soc. Mat. Mex. (3) \textbf{28} (2022), no.~3, Paper No. 60, \DOI{10.1007/s40590-022-00453-4}, \arXiv{2204.01858v1}.

\bibitem{Laurent91}
Michel Laurent, \emph{Sur quelques r{\'e}sultats r{\'e}cents de transcendance}, Ast{\'e}risque \textbf{198--200} (1991), 209--230.

\bibitem{Laurent94}
\bysame, \emph{Linear forms in two logarithms and interpolation determinants}, Acta Arith. \textbf{66} (1994), no.~2, 181--199, \DOI{10.4064/aa-66-2-181-199}.

\bibitem{Matsusaka}
Toshiki Matsusaka, \emph{One of the numbers {$Z_{\mathcal{A}}(3)$} and {$Z_{\mathcal{A}}(5)$} is non-zero}, 2026, Preprint, \arXiv{2611.36287v1}.

\bibitem{MurataPomerance}
Leo Murata and Carl Pomerance, \emph{On the largest prime factor of a {M}ersenne number}, Number Theory, CRM Proc. Lecture Notes, vol.~36, Amer. Math. Soc., Providence, RI, 2004, pp.~209--218, \DOI{10.1090/crmp/036/16}.

\bibitem{MurtySeguin}
M.~Ram Murty and Fran{\c{c}}ois S{\'e}guin, \emph{Prime divisors of sparse values of cyclotomic polynomials and {W}ieferich primes}, J. Number Theory \textbf{201} (2019), 1--22, \DOI{10.1016/j.jnt.2019.02.016}.

\bibitem{MurtyWong}
M.~Ram Murty and Siman Wong, \emph{The {ABC} conjecture and prime divisors of the {L}ucas and {L}ehmer sequences}, Number Theory for the Millennium, III (Urbana, IL, 2000), A K Peters, Natick, MA, 2002, pp.~43--54.

\bibitem{RosserSchoenfeld}
J.~Barkley Rosser and Lowell Schoenfeld, \emph{Approximate formulas for some functions of prime numbers}, Illinois J. Math. \textbf{6} (1962), no.~1, 64--94, \DOI{10.1215/ijm/1255631807}.

\bibitem{ShoreyStewart81}
Tarlok~N. Shorey and Cameron~L. Stewart, \emph{On divisors of {F}ermat, {F}ibonacci, {L}ucas and {L}ehmer numbers, {II}}, J. London Math. Soc. (2) \textbf{23} (1981), no.~1, 17--23, \DOI{10.1112/jlms/s2-23.1.17}.

\bibitem{Stewart75}
Cameron~L. Stewart, \emph{The greatest prime factor of $a^n-b^n$}, Acta Arith. \textbf{26} (1975), no.~4, 427--433, \DOI{10.4064/aa-26-4-427-433}.

\bibitem{Stewart77}
\bysame, \emph{On divisors of {F}ermat, {F}ibonacci, {L}ucas, and {L}ehmer numbers}, Proc. London Math. Soc. (3) \textbf{35} (1977), no.~3, 425--447, \DOI{10.1112/plms/s3-35.3.425}.

\bibitem{Stewart13}
\bysame, \emph{On divisors of {L}ucas and {L}ehmer numbers}, Acta Math. \textbf{211} (2013), no.~2, 291--314, \DOI{10.1007/s11511-013-0105-y}.

\bibitem{Waldschmidt}
Michel Waldschmidt, \emph{Diophantine approximation on linear algebraic groups}, Grundlehren Math. Wiss., vol. 326, Springer, Berlin, 2000, \DOI{10.1007/978-3-662-11569-5}.

\bibitem{Yamada}
Tomohiro Yamada, \emph{A note on the paper by {B}ugeaud and {L}aurent ``{M}inoration effective de la distance $p$-adique entre puissances de nombres alg{\'e}briques''}, J. Number Theory \textbf{130} (2010), no.~9, 1889--1897, \DOI{10.1016/j.jnt.2010.02.018}, \arXiv{math/0607072v3}.

\bibitem{Yu13}
Kunrui Yu, \emph{{$p$}-adic logarithmic forms and a problem of {E}rd{\H{o}}s}, Acta Math. \textbf{211} (2013), no.~2, 315--382, \DOI{10.1007/s11511-013-0106-x}.

\end{thebibliography}

\end{document}